\documentclass[11pt]{amsart}
\usepackage{color}
\usepackage{amssymb}
\usepackage{amsthm}
\usepackage{amsmath}
\usepackage[all]{xy}
\usepackage{graphicx}
\usepackage{enumerate}
\usepackage{MC_macros}
\usepackage[hidelinks]{hyperref}
\usepackage{cleveref}
\usepackage{tikz}
\usetikzlibrary{arrows.meta, positioning, calc,shapes}

\newcommand{\alga}{\mathbf A}

\newcommand{\algb}{\mathbf B}
\newcommand{\algc}{\mathbf C}

\usepackage[textsize=tiny]{todonotes}

\newtheorem{theorem}{Theorem}[section]
\newtheorem{definition}[theorem]{Definition}
\newtheorem{lemma}[theorem]{Lemma}
\newtheorem{proposition}[theorem]{Proposition}
\newtheorem{remark}[theorem]{Remark}
\newtheorem{example}[theorem]{Example}
\newtheorem{corollary}[theorem]{Corollary}
\begin{document}
\title{A categorical relationship between McCarthy algebras and Kleene lattices}
\author{Davide Fazio, Francesco Paoli, Gavin St.\,John }
\begin{abstract}
The $3$-valued logics of Kleene and McCarthy are among the most widely used frameworks for reasoning about partial recursive predicates in theoretical computer science. From the perspective of algebraic logic, these logics correspond to the varieties of \emph{Kleene lattices} and \emph{McCarthy algebras}, respectively. However, the relationships between these algebraic structures have remained relatively underexplored. In this paper, we provide constructions that yield (partial) mappings from the variety of Kleene lattices to the variety of McCarthy algebras, and back. In particular, we show that the algebraic category of Kleene lattices is equivalent to a subcategory of the category of McCarthy algebras, and that every object of a category of ordered algebras based on McCarthy algebras is a colimit of its substructures from a corresponding category based on Kleene lattices.
\end{abstract}
\maketitle

\section{Introduction}

$3$-valued logics have often been proposed as suitable models for reasoning in computer science. In his \emph{Introduction to Metamathematics} \cite[§ 64]{Kleene}, S.C. Kleene explores the behaviour of the propositional connectives in the context of reasoning about partial recursive predicates. When evaluating such a predicate $P$ applied to an argument $x$, the computation may either terminate and return a classical value ($0$, “false”, or $1$, “true”) if $P$ is defined for $x$, or fail to produce any result at all. In the latter case, it is convenient to assign the value $\varepsilon$ (“undefined”) to $Px$. Kleene further proposes a plausible criterion for determining the values of compound sentences formed from such atomic formulas using the standard connectives of negation, disjunction and conjunction. The outcome is the $3$-element algebra $\mathbf{SK}=\str{\{ 0,1,\varepsilon\}, \land, \lor, {'}, 0,1}$ of type $\tau = (2,2,1,0,0)$, whose operation tables are displayed in Figure \ref{fig:K3}.
\begin{figure}[ht]
    \centering
   \begin{tabular}
[c]{c|c}
 & $'$\\\hline
$0$ & $1$\\
{$\varepsilon$} & {$\varepsilon$}\\
{$1$} & {$0$}%
\end{tabular}
\qquad%
\begin{tabular}
[c]{c|ccc}%
$\wedge$ & {$0$} & {$\varepsilon$} & {$1$}\\\hline
{$0$} & {$0$} & {$0$} & {$0$}\\
{$\varepsilon$} & {$0$} & {$\varepsilon$} & {$\varepsilon$}\\
{$1$} & {$0$} & {$\varepsilon$} & {$1$}
\end{tabular}
\qquad%
\begin{tabular}
[c]{c|ccc}%
$\vee$ & {$0$} & {$\varepsilon$} & {$1$}\\\hline
{$0$} & {$0$} & {$\varepsilon$} & {$1$}\\
{$\varepsilon$} & {$\varepsilon$} & {$\varepsilon$} & {$1$}\\
{$1$} & {$1$} & {$1$} & {$1$}%
\end{tabular}
    \caption{\small The Cayley tables for the 3-element algebra $\mathbf{SK}=\str{\{ 0,1,\varepsilon\}, \land, \lor, {'}, 0,1}$. The operations $\land,\lor$ denote the (strong) Kleene conjunction and disjunction, respectively. } \label{fig:K3}
\end{figure}
What is generally known as \emph{(strong) Kleene logic} is none other than the logic induced by the $\tau$-matrix $\langle \mathbf{SK},\{ 1\} \rangle$, namely, the logic $\vdash_\mathrm{SK}$ of type $\tau$ such that, for all sets $\Gamma \cup \{ \varphi\}$ of $\tau$-formulas, $\Gamma \vdash_\mathrm{SK} \varphi$ iff for all valuations $v$ to $\mathbf{SK}$, if $v(\gamma) = 1$ for all $\gamma \in \Gamma$, then $v(\varphi) = 1$.

A different proposal for the lazy evaluation of partial predicates, often referred to as ``short-circuit evaluation'', particularly attractive for computing purposes and used in several programming languages, such as Haskell and OCaml (although the function is currently supported also in non purely functional programming languages, as Java and Python), is given by \emph{McCarthy logic} \cite{Mc59}, another $3$-valued logic whose conjunction, unlike the strong Kleene conjunction, is non-commutative. 
McCarthy logic has proven to be very useful in the process-algebraic treatments of computational processes affected by errors \cite{BP98, AldiniMezzina}. In addition to the standard operations on processes -- including non-deterministic choice, sequential and parallel composition -- the process algebra formalisms studied in \cite{BP98} and \cite{AldiniMezzina} are enriched with a constant modelling the error process and conditional guard statements of the form $\varphi :\to P$. Here, $\varphi$ is a logical formula and $P$ a process, with the intended meaning: in case $\varphi$ holds (in a certain logic) then execute $P$. Although the two aforementioned approaches differ in their choice of logic for handling conditional guards, they both agree on the necessity of including McCarthy conjunction. This operator is essential for properly modelling the sequential composition of conditional guards, witnessed by the axiom $\varphi:\to (\psi:\to P) = \varphi~\mathsf{and}~ \psi:\to P$, where $\mathsf{and}$ denotes McCarthy conjunction.

Consider then the $3$-element algebra $\mathbf{MK}=\str{\{ 0,1,\varepsilon\}, \mc, +, {'}, 0,1}$ of type $\tau = (2,2,1,0,0)$, whose operation tables are displayed in Figure \ref{fig:M3}. 

\begin{figure}[h]
    \centering
    $\begin{array}{c|c}
         &'  \\ \hline
        0&1 \\
        \ee&\ee \\
         1&0
                  
    \end{array}
    \qquad
    \begin{array}{c|ccc}
        \mc  &  0& \ee & 1 \\ \hline
            0& 0 & 0 & 0 \\
             \ee &  \ee  & \ee & \ee \\
             1 &  0 & \ee & 1
    \end{array}
    \qquad
    \begin{array}{c|ccc}
        \jc  &  0& \ee & 1 \\ \hline
            0& 0 & \ee & 1 \\
             \ee &  \ee  & \ee & \ee \\
             1 & 1 & 1 & 1
    \end{array}$
    \caption{\small The Cayley tables for the 3-element algebra $\mathbf{MK} = \str{\{0,1,\varepsilon\}, \mc,\jc, {'}, 0,1 }$. The operations $\mc,\jc$ denote the McCarthy conjunction and disjunction, respectively. } \label{fig:M3}
\end{figure}

\emph{McCarthy logic} is the logic induced by the $\tau$-matrix $(\mathbf{MK},\{ 1\})$, namely, the logic $\vdash_\mathrm{MK}$ of type $\tau$ such that, for all sets $\Gamma \cup \{ \varphi\}$ of $\tau$-formulas, $\Gamma \vdash_\mathrm{MK} \varphi$ iff for all valuations $v$ to $\mathbf{MK}$, if $v(\gamma) = 1$ for all $\gamma \in \Gamma$, then $v(\varphi) = 1$.

Note that, in both $\mathbf{SK}$ and $\mathbf{MK}$, restricting the operations to $\{0,1\}$ yields the $2$-element Boolean algebra $\m 2$. Consequently, both Kleene logic and McCarthy logic are \emph{subclassical}. This is consistent with the intuition that classical logic is adequate in the limiting case where the predicates under consideration are total (i.e., defined everywhere). 

Altogether, Kleene logic is well-known and extensively studied: see e.g., \cite{EgRo} for an overview and \cite{Abdallah, Turner} for further applications to computer science. In contrast, despite its clear relevance to computer science, McCarthy logic appears to have been researched somewhat less thoroughly, sometimes under the alternate denomination of \emph{conditional logic} \cite{KTB, FittingChildren,Indrzejczak_Petrukhin_2024, Nishi, Takano, Guzmancalc}. 

There is some literature on algebraic structures corresponding to these $3$-valued logics. The variety of \emph{Kleene lattices}, generated by $\mathbf{SK}$ \cite{Kalman, Pynko, APR}, is an important and well-studied subvariety of the variety of De Morgan lattices. Although Kleene logic fails to be algebraisable or even protoalgebraic, it is reasonable to claim that Kleene lattices can be identified as its algebraic counterpart since they form the class of the algebra reducts of its Suszko-reduced matrix models \cite{APR, PP}. On the other hand, the algebras in the variety generated by $\mathbf{MK}$ are called \emph{McCarthy algebras} in \cite{Konikowska, BSt2025, BGPS}. Their constant-free reducts are called \emph{C-algebras} in \cite{Guzmanalg, Kucinski, Kalesha}.

Despite the similarities in their motivations, the $3$-valued logics of Kleene and McCarthy have, to the best of our knowledge, never been studied within a unified framework, or subjected to systematic comparative analysis. The same observation applies to their corresponding classes of algebras. In this paper, we aim to undertake a first attempt at exploring the mutual relationships between the algebraic semantics of these logics. Our approach will be both algebraic and categorical.  Specifically, we employ algebraic and order-theoretic methods to demonstrate that every object of a category of ordered algebras based on McCarthy algebras is a colimit of its substructures from a corresponding category based on Kleene lattices.

In \Cref{sanmarzano} we introduce the ordered and algebraic structures that will be the focus of this paper: involutive posets and lattices, (pseudo-)Kleene lattices, double (unital) bands, i-ubands, and McCarthy algebras. This section is not entirely expository, because it contains new results on C-algebras and McCarthy algebras.
In \Cref{uvapassa} we explore two constructions, aimed at establishing connections between McCarthy algebras and Kleene lattices. The first construction is a translation that allows the McCarthy product and sum to be term-defined in the language of Kleene lattices. Applying this translation, which appeared first in \cite{Nishi} as a translation of logics, we verify that every Kleene lattice has a term reduct that is a McCarthy algebra. The second construction investigates whether this induced McCarthy algebra retains sufficient information to reconstruct the original Kleene lattice. Specifically, in any McCarthy algebra $\alga = \str{A, \cdot, +, {'}, 0, 1}$ we term-define a partial order $\preceq$ (distinct from any of $\alga$'s Green's preorders) such that $\str{A, \preceq, {'}, 0, 1}$ is a pseudo-Kleene poset -- though not necessarily a Kleene lattice, or even a lattice. 

In Section \ref{tenerume} we characterise the class of pseudo-Kleene posets that arise via the latter construction, calling them \emph{\ppk s with the psp-condition}. In such posets, it is always possible to define operations of product and sum that satisfy the properties of the corresponding McCarthy operations. Combining these two mappings, we obtain a bijective correspondence between \ppk s with the psp-condition and McCarthy algebras. 

Finally, in \Cref{spinacio}, we verify that this bijection can be lifted to a proper categorical equivalence between the algebraic category of McCarthy algebras and a category based on \ppk s with the psp-condition. From this, we immediately obtain that a category of ordered algebras based on Kleene lattices is equivalent to a subcategory of the algebraic category of McCarthy algebras. Furthermore, if we slightly relax the conditions that define morphisms in the latter category, it turns out that every McCarthy algebra can be viewed (loosely speaking) as a colimit of its subalgebras arising from Kleene lattices.

\section{Preliminaries}\label{sanmarzano}

In this section, we include some basic information on the ordered and algebraic structures we will be focusing on in this paper, aimed at making the article as self-contained as possible. For any unexplained universal algebraic notation and terminology, see e.g., \cite{BS}, while for category-theoretic notions, see e.g., \cite{MacLane}. In particular, we use $\approx$ as a symbol for formal identity and $=$ for the equality relation. Also, given an algebra $\mathbf{A}$ and $X \subseteq A$, we use $\mathrm{Sg}^\mathbf{A}(X)$ for the subalgebra of $\mathbf{A}$ generated by $X$, omitting the superscript when no danger of confusion is impending and outer braces when $X$ is either a singleton or a pair.

\subsection{Involutive posets and lattices, Kleene lattices}\label{sec:prel_invposetsandlattices}

Recall that an \emph{involutive poset} is a structure $\poset{P}=\str{P,\leq,{}'}$ such that $\str{P,\leq}$ is a poset and the operation $'$ is an antitone involution; i.e., $x'' = x$ and $x\leq y \implies y'\leq x'$. 
A \emph{bounded involutive poset} (see e.g., \cite{DGG}) is simply a $0$-pointed involutive poset $\poset{P}$, where the constant $0$ is the least element of $\poset{P}$. 
Consequently, the element $1:=0'$ is the greatest element, necessarily, in any bounded involutive poset $\poset{P}$; in this way we denote the structure of $\poset{P}$ by $\str{P,\leq,{}',0,1}$, where $0\leq x \leq 1$ holds for each $x\in P$.

For two elements $a,b$ in a poset $\poset{P}$, we write $a\land b$ (resp., $a\vee b$) to denote the greatest lower bound (resp., least upper bound) for the set $\{a,b\}$ whenever it exists; $\land$ is called the (partial) \emph{meet} and $\vee$ the (partial) \emph{join}. 
If $\poset{P}$ is an involutive poset, then $\land$ and $\vee$ satisfy a \emph{De~Morgan} duality; namely, if $a\land b$ exists then $a'\vee b' = (a\land b)'$ and, similarly, if $a\vee b$ exists then $a'\land b' = (a\vee b)'$.
While, in general, $\land$ and $\vee$ are only partial operations over a poset, they still exhibit the behaviour of lattice connectives when they exist. 
For instance, $\land$ and $\vee$ are idempotent and, when defined, are commutative and satisfy the absorption laws; i.e., if $a\land b$ (resp., $a\vee b$) exists then $ b\land a = a\land b$ (resp., $ b\vee a = a\vee b$) and $a = a\vee (a\land b)$ (resp., $a = a\land (a\vee b)$). 
Moreover, they satisfy (partial) associativity laws, namely, if $a\land b$, $b\land c$, and $(a\land b) \land c$ exist, then $a\land (b \land c)$ exists and coincides with $(a\land b) \land c$; in which case we denote the common value by $a\land b \land c$. The same holds for $\vee$.

    A \emph{pseudo-Kleene poset} is an involutive poset $\poset{P}$ in which the meet $x\land x'$ exists (or equivalently, the join $ x\vee x'$ exists) for each $x\in P$, and for each $x,y\in P$ the following holds:
    \begin{equation}\tag{Kleene-regularity}\label{eq:kr}
        x\land x'\leq y \vee y'.
    \end{equation}

Throughout the article, we will often use the notation $\Fa{x}$ to denote the element $x\land x'$, and $\Ta{x}$ to denote $x\vee x'$. 
In this way, \ref{eq:kr} is simply written $\Fa{x} \leq \Ta{y}$. 
Clearly, in an involutive poset, for $\mathtt{c}\in \{\Fa{},\Ta{}\}$, $\mathtt{c}_{x} = \mathtt{c}_{x'} = \mathtt{c}_{\Ta{x}} = \mathtt{c}_{\Fa{x}}$; we will use these facts without reference. 

Unsharp orthogonal posets were introduced in \cite{Fazio} to provide a common framework encompassing certain classes of bounded involution posets of particular interest in algebraic logic, especially in the logico-algebraic approach to quantum mechanics.
An \emph{unsharp orthogonal poset} (UOP, for short) is a bounded pseudo-Kleene poset $\poset{P}$ satisfying, for all $x,y\in P$:
\begin{equation}\tag{orthogonality}\label{eq:orthog} 
    x \leq y' \quad\implies\quad x\vee y \text{ exists in $\poset{P}$}
\end{equation}
or, equivalently, $x\land y$ exists in $\poset{P}$ whenever $x' \leq y$. It is readily seen that the involution ${}'$ of a UOP need not be an orthocomplementation; equivalently, not every UOP is an orthoposet (cf. \cite{Beran}). Examples of UOPs whose involution is not an orthocomplementation abound in mathematics. Consider, for instance, the real unit interval $[0,1]$, equipped with its usual order and the involution $x\mapsto x'=1-x$.

Given a UOP $\poset{P}$, $a\in P$ is said to be \emph{sharp} provided that $\Fa{a} = 0$ (and so $\Ta{a} =1$). 
We denote by $\mathrm{Sh}(\poset{P})$ the set of sharp elements of a UOP $\poset{P}$. 
An \emph{orthogonal poset} \cite{Chajdaorthogonal} (OP, for short) is a UOP $\poset{P}$ such that $\mathrm{Sh}(\poset{P})=P$. Orthomodular posets are among the best-known examples of orthogonal posets. A standard example is the poset $\mathbf{P}(\mathcal{H})$ of orthogonal projections on a separable Hilbert space $\mathcal{H}$, equipped with the orthocomplementation ${}^\perp:P(\mathcal{H})\to P(\mathcal{H})$ defined by $Q^\perp=\mathbb{I}-Q$, where $\mathbb{I}$ denotes the identity operator, and with the \emph{partial} orthogonal join operation $+$. Its canonical order $\leq_c$ is defined, for all $P,Q\in P(\mathcal{H})$, by
\[
P\leq_c Q
\quad\Longleftrightarrow\quad
\mathrm{Tr}(\rho P)\leq\mathrm{Tr}(\rho Q)
\quad\text{for every density operator }\rho\text{ on }\mathcal{H}.
\]
Even more, $\leq_{c}$ turns to be a lattice order \cite[Chapter III]{Beran}. A lattice-ordered UOP (resp., OP) is called a \emph{pseudo-Kleene lattice} (resp., \emph{ortholattice}) (see e.g., \cite{Chajda2}, \cite{Beran}). 
The classes of unsharp orthogonal posets, orthogonal posets, pseudo-Kleene lattices and ortholattices will be denoted by $\Var{UOP}$, $\Var{OP}$, $\Var{PKL}$ and $\Var{OL}$, respectively. As customary, any pseudo-Kleene lattice (ortholattice) $\alga$ will be treated as an algebra $\langle A,\land,\lor,{}',0,1 \rangle$ of type $(2,2,1,0,0)$. So, $\Var{PKL}$ and $\Var{OL}$ are indeed varieties of bounded involutive lattices.

A \emph{Kleene lattice} \cite{Kalman} is a distributive pseudo-Kleene lattice. 
As a consequence, Kleene lattices also form a variety, denoted $\Var{KL}$. It is well-known (see e.g., \cite{Kalman}) that $\Var{KL}$ is generated by the $3$-element algebra $\mathbf{SK}$ mentioned in the introduction.

Among the order-theoretic and algebraic properties enjoyed by the orthogonal poset of projections on a separable Hilbert space $\mathcal{H}$, paraorthomodularity is of particular importance. A UOP $\alga$ is said to be \emph{paraorthomodular} \cite{GLP} if it satisfies the further condition
\[x\leq y \text{ and } x'\land y = 0 \implies x = y.\] 
From now on, paraorthomodular UOPs will be simply called paraorthomodular posets. Over orthogonal posets (ortholattices), paraorthomodularity is equivalent to the better-known orthomodularity condition \cite{Beran}:\[x\leq y\qquad\text{implies}\qquad y= x\lor (x'\land y).\] And actually, $\mathbf{P}(\mathcal{H})$ is a prominent example of an orthomodular ortholattice. However, there are paraorthomodular pseudo-Kleene lattices that fail to be orthomodular. Examples abound in the realm of quantum structures, cf. p.~\pageref{pag:examplespectral ordering} below and \cite{GLP}.

Finally, a UOP $\alga$ is said to be \emph{super-paraorthomodular} \cite{Fazio} if it satisfies the condition  
\begin{equation}\label{eq:sp-cond}\tag{sp-condition}
    x\leq y \implies x\vee(x' \land y) = (x\vee x')\land y.
\end{equation}

We note that for any UOP, the \ref{eq:sp-cond} entails the paraorthomodular condition, but the converse need not hold.\footnote{Indeed, assuming $x\leq y$ and $x'\land y = 0$, the \ref{eq:sp-cond} entails $x\vee(x' \land y) = (x\vee x')\land y$ from the former assumption, and we find $y = 1\land y=(x' \land y)'\land y= (x\vee y')\land y\leq (x\vee x')\land y = x\vee(x' \land y) =x\vee 0 = x$.} Moreover, it can be seen that, in the realm of ortholattices, super-paraorthomodularity coincides with orthomodularity, as any ortholattice satisfies the identity $x\lor x'\approx 1$. Furthermore, if $\alga$ is a lattice, the \eqref{eq:sp-cond} can be replaced by identities.

In many respects, super-paraorthomodular lattices stand in the same relationship to pseudo-Kleene lattices as orthomodular lattices do to ortholattices. Indeed, just as orthomodular lattices can be viewed as \emph{pastings} of Boolean algebras, in the sense that, for any orthomodular lattice $\mathbf{A}$ and any $x,y\in A$, $x\leq^{\mathbf{A}}y$ if and only if $x\leq^{\mathbf{B}}y$ for some Boolean subalgebra $\mathbf{B}$ of $\mathbf{A}$, super-paraorthomodular lattices are precisely those pseudo-Kleene lattices that can be regarded as pastings of their distributive (Kleene) subalgebras.
\begin{proposition}\label{t:subKleene}\cite[Definition 2.15, Theorem 3.13]{Fazio} Let $\mathbf{A}$ be a pseudo-Kleene lattice. The following are equivalent:
\begin{itemize}
    \item $\alga$ is a super-paraorthomodular lattice;
    \item For any $x,y\in A$, $x\leq y$ if and only if there exists a Kleene subalgebra $\algb$ of $\alga$ such that $x\leq^{\algb}y$ (and so $x$ and $y$ generate a distributive subalgebra of $\alga$).
\end{itemize}    
\end{proposition}
Moreover, 
\begin{itemize}
    \item  once ordered under \emph{Olson's spectral ordering} (see p.~\pageref{pag:examplespectral ordering}) the set $\mathcal{E}(\mathcal{H})$ of effects over a separable Hilbert space can be endowed with the structure of a \emph{complete} super-paraorthomodular lattice \cite[Theorem~3.7]{Fazio};
    \item the sharp elements of super-paraorthomodular lattices always form an orthomodular poset \cite[Lemma~3.18]{Fazio};
    \item it is possible to establish a forbidden configuration theorem and an embryonic theory of commutativity that generalise some well-known results concerning orthomodular lattices \cite[Sec.~4.1.--4.2.]{Fazio}.
\end{itemize}

Let $\alga = \str{A, \leq^\alga,{}'^\alga, 0^\alga, 1^\alga}$ be a bounded involutive poset. A bounded involutive poset $\algb = \str{B, \leq^\algb,{}'^\algb, 0^\algb, 1^\algb}$ is a \emph{sub-involutive poset} of $\alga$ if $B \subseteq A$ and all the primitive operations and relations of $\algb$ are the restrictions to $B$ of the corresponding operations and relations of $\alga$. $\algb$ is a \emph{sub-(pseudo)-Kleene lattice} of $\alga$ if it is a sub-involutive poset of $\alga$ which is a (pseudo)-Kleene lattice and, moreover, the existing joins and meets of $\alga$ coincide with the corresponding joins and meets of $\algb$.

\subsection{Double bands and McCarthy algebras}

Recall that a \emph{band} \cite[Ch.~2]{Petrich} is an idempotent semigroup $\str{A, \cdot}$, while a \emph{unital band} is an idempotent monoid $\str{A, \cdot, \miden}$. When this is not prejudicial to comprehension, occurrences of $\cdot$ will be replaced by plain juxtaposition. A band is called \emph{left-regular} if it satisfies the identity $xyx \approx xy$, and it is called \emph{right-regular} if it satisfies the mirrored identity  $xyx \approx yx$. It is easily verified that a band is commutative iff it is both left-regular and right-regular.

Recall, moreover, that a \emph{double band} \cite{LL} is an algebra $\alga = \str{A, \cdot, +}$ of type $(2,2)$ such that both $\str{A, \cdot}$ and $\str{A, +}$ are bands. $\alga$ is called \emph{left-regular} if both $\str{A, \cdot}$ and $\str{A, +}$ are left-regular bands.

An \emph{i-band} is an algebra $\str{A,\cdot,\nc{}}$ of type $(2,1)$ such that $\str{A,\cdot}$ is a band and $\nc{}$ is a unary operation satisfying $\nnc{x} \approx x$. 
A \emph{unital} i-band (\emph{i-uband} for short) is simply the expansion by a constant $\miden$ that serves as a two-sided unit; i.e., where $\str{A,\cdot, \miden}$ is an idempotent monoid.
A \emph{pointed} i-uband is an algebra $\str{A,\cdot,\nc{},\mathsf{f}, \miden}$ such that $\str{A,\cdot,\nc{}, \miden}$ is an i-uband and $\miden ' = \mathsf{f}$. 
All i-bands have a double band term reduct, by setting $x + y := (x'\cdot y')'$, which we will refer to as the \emph{De~Morgan dual} for $\cdot$.
Hereafter, we will view i-ubands in this expanded signature; e.g., pointed i-ubands as algebras $\str{A,\cdot, +, \nc{}, \mathsf{f}, \miden}$ in the expanded type $ \langle 2,2,1,0,0 \rangle$. 
As before, we will often use juxtaposition to denote $\cdot$, and will assume it binds tighter than any other operation symbol, aside from the involution $'$.
We also generally denote the constants $\mathsf{f}, \miden$ by $0,1$, respectively.

Due to the De~Morgan laws, any (unital) i-band identity $(\mathsf{eq})$ is \emph{De~Morgan equivalent} to an identity $(\mathsf{eq})^\dual$, obtained from $(\mathsf{eq})$ by simultaneously and uniformly swapping all instances of $\cdot$ with $+$ (and $1$ with $0$), and vice versa.  


A \emph{McCarthy algebra} is a member of the variety of pointed i-ubands generated by $\mathbf{MK}$, denoted by $\Var{M}$. 
An axiomatisation for (the constant-free reduct) of McCarthy algebras was first shown by Guzm\'{a}n and Squier \cite{Guzmanalg}, where they are referred to as \emph{C-algebras}.  
Here, we will use this nomenclature to refer to the variety generated by the constant-free reduct of $\m{MK}$.
In this way, sometimes we will refer to McCarthy algebras as \emph{unital} C-algebras.
\begin{proposition}[{\cite[Cor.~2.7]{Guzmanalg}}]\label{t:GuzAx}
    An i-band is a C-algebra iff it satisfies the following identities:
    \begin{align*}
        x (x\jc y)&\approx x 
        \label{eq:leftabs}\tag{left-absorption}\\
    x(y\jc z)&\approx xy \jc xz 
        \label{eq:leftdist}\tag{left-distributivity}\\
    (x\jc y) z& \approx xz \jc \nc{x}yz
        \label{eq:paradist}\tag{right-para\allowbreak distributivity}\\
    xy + yx &\approx yx + xy 
        \label{eq:Guz}\tag{wk-commutativity}
    \end{align*}
Moreover, an i-uband is a McCarthy algebra iff its constant-free reduct is a C-algebra.
\end{proposition}

As it will be convenient later on, we use an alternative characterization provided in \cite[Theorem~5.2]{BSt2025}. 

\begin{proposition}\label{t:equivAxioms}
    The variety of McCarthy algebras is axiomatised relative to pointed {\iname}s by identities for \eqref{eq:leftabs} and the following:
    \begin{align*}
    xy &\approx x(\nc{x}\jc y) 
        \label{eq:divis}\tag{left-divisibility}\\
    (x + x')y &\approx xy \jc \nc{x}y 
        \label{eq:orthodist}\tag{right-ortho\allowbreak distributivity}\\
    (x + x') (y + y') &\approx (y + y') (x + x')
        \label{eq:comlocalunits}\tag{local-unit commutativity}
    \end{align*}
\end{proposition}
We note that the identities displayed above hold also for C-algebras, as they do not contain constants and thus hold in the constant-free reduct of $\m{MK}$. 
Moreover, these identities, relative to i-bands satisfying \ref{eq:leftabs}, provide an equivalent axiomatisation of C-algebras (see \Cref{rem: C-alg ax}). The De Morgan duals of each condition will be marked by a tick.

As it will be notationally convenient and evocative for what follows, let us define the following unary term-operations in the language of {\iname}s: 
\begin{align*}
    \tc{x}&:=x\jc \nc{x} &&\fc{x}:= x\mc \nc{x} \tag{the local extrema}
\end{align*}
Using this notation, we remark that
\eqref{eq:orthodist} and its dual are given by $\tc{x} y \approx xy +x'y$ and $\fc{x}+y \approx (x+y)(x'+y)$, respectively, while \eqref{eq:comlocalunits} and its dual by $\tc{x}\tc{y}\approx \tc{y}\tc{x}$ and $\fc{x}+\fc{y}\approx \fc{y}+\fc{x}$.

\begin{proposition}[{\cite[Theorem~5.24]{BSt2025}}]\label{t:unitcoh}
    Let $\m A$ be a C-algebra. 
    Then  
    $$\fc{a}=\fc{a'} = \fc{\tc{a}} = \fc{\fc{a}}
    \quad\text{and}\quad
    \tc{a}=\tc{a'} = \tc{\fc{a}} = \tc{\tc{a}}.$$
    for each $a\in A$. Moreover, the following identities hold:
    \begin{align*}
    xyx &\approx xy 
        \label{eq:leftreg}\tag{left-regularity}\\
     \tc{x}\mc x &\approx x \approx x\mc \tc{x}
        \label{eq:localunits}\tag{local units}\\
    \tc{y}\mc xy &\approx \tc{x}\mc yx 
        \label{eq:A3}\tag{local commutativity}\\
    \fc{x}\jc y &\approx \tc{x}\mc y
        \label{eq:coherence}\tag{left-coherence}
\end{align*}
    If $\m A$ is McCarthy, then it satisfies \em{(locally complemented)}: $\tc{x}\approx x + 1 $.
\end{proposition}

Due to the identity \eqref{eq:leftreg}${}^\dual$, the relation ${\leq_+} := \{(x,y)\in A\times A : x + y = y\}$ is a partial order (with least element $0$) over any (unital) C-algebra.
In \cite{BSt2025}, it is shown that this relation reveals significant structural properties of a McCarthy algebra $\m A$. 
In particular, it is verified that $\leq_+$ becomes a join-semilattice order with least element $0$ when restricted to its \emph{skeleton} $\mathit{I}_{\m A}:= \{ i\in A: i = \fc{i}  \}$, where the join is simply the restriction of $+$ to $\mathit{I}_{\m A}$ (due to the identity \eqref{eq:comlocalunits}). 
Moreover, the universe $A$ is the disjoint union of intervals $[\fc{i},\tc{i}] := \{ a\in A: \fc{i}\leq_+ a\leq_+ \tc{i}\}$ for $i\in \mathit{I}_{\m A}$, each supporting the structure of a Boolean algebra whose lattice meet and join are the restriction of $\cdot$ and $+$, respectively; negation is the restriction of the involution $'$; and the bounds are simply $\fc{i}$ and $\tc{i}$.


It is also shown in \cite[Section~6.1]{BSt2025} how to obtain a McCarthy algebra from any semilattice with a least element. 
The following example will be instructive later on.
\begin{example}\label{ex: 10elm}
Consider the 5-element non-modular lattice $\mathit{N}_5$. 
Viewing $\mathit{N}_5$ as a join-semilattice, a McCarthy algebra $\mathit{N}_5[\m 2]$ is constructed by assigning to each node $i\in \{\bot, a,b,c,\top\}$ a copy $\m 2_i$ of the 2-element Boolean algebra over the set $\{\fc{i},\tc{i}\}$.  
The operations of $\mathit{N}_5[\m 2]$ are defined as follows: the constants $0$ and $1$ are $\fc{\bot}$ and $\tc{\bot}$, respectively; 
the involution $'$ restricts locally to the negation in each $\m 2_i$; and its multiplication $\cdot$ is defined, for symbols $x,y\in \{\fc{},\tc{}\}$ and $i,j\in \mathit{N}_5$, via
$$x_i \cdot y_j =\left\{ \begin{array}{c l}\fc{i} & \text{if $x=\fc{}$}\\ y_{i\vee j} &\text{if $x=\tc{}$} \end{array} \right.$$
Viewed in terms of the order $\leq_+$, $\mathit{N}_5[\m 2]$ is obtained by placing a 2-element Boolean algebra on top of each node in $\mathit{N}_5$.
$$
\begin{array}{c | c}
\text{\qquad The semilattice $\mathit{N}_5$ \qquad} & \text{\qquad The poset $\str{\mathit{N}_5[\m 2],\leq_+}$ \qquad}\\ \hline
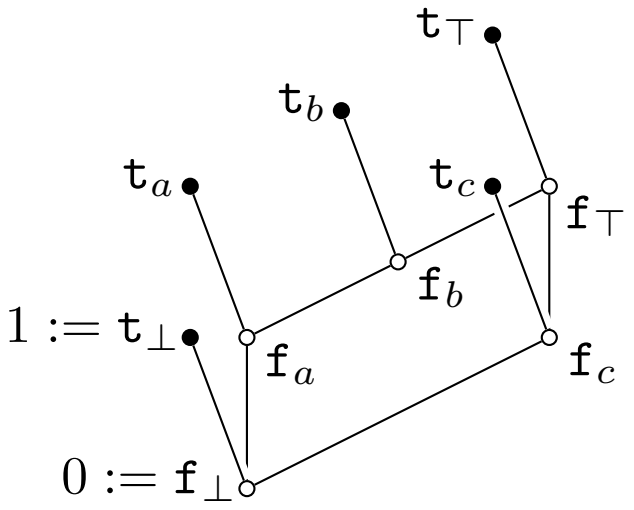
\begin{tikzpicture}[>=latex,line join=bevel,scale = .5, font = \small, every node/.style={circle, draw, fill=white}, inner sep = 1pt, baseline={(current bounding box.center)}]
\node[label = {[below right] $\bot$}] (bot) at (0,0) {};
\node[label = {[right] $\top$}] (top) at (0,4) {};
\node[label = {[left] $~a$}] (a) at (-1.75,1){};
\node[label = {[left] $~b$}] (b) at (-1.75,3){};

\node[label = {[right] $c$}] (c) at (2,2){};
\draw (bot) -- (a) -- (b) -- (top) -- (c) -- (bot);
\end{tikzpicture}
&
\begin{tikzpicture}[>=latex,line join=bevel,scale = .5, font = \small, every node/.style={circle, draw, fill=white}, inner sep = 1pt, baseline={(current bounding box.center)}]
\node[label = {[left] { $0:=\fc{\bot}$}}] (bot) at (-2,0) {};
\node[label = {[below right]  $~\fc{a}$}, above of = bot] (a) {};
\node[label = {[below right] $~\fc{b}$}] (b) at (0,3){};
\node[label = {[below right] $~\fc{c}$}] (c) at (2,2){};
\node[label = {[below right] $~\fc{\top}$}, above of = c] (top) {};
\draw (bot) -- (a) -- (b) -- (top) -- (c) -- (bot);
%
\node[label = {[left] { $1:=\tc{\bot}$}}, fill = black] (1bot) at (-2.75,2) {};
\node[label = {[left]  $\tc{a}$}, above of = 1bot, fill = black] (1a) {};
\node[label = {[left] $\tc{b}$}, fill = black] (1b) at (-0.75,5){};
\node[label = {[left] $\tc{c}$}, fill = black] (1c) at (1.25,4){};
\node[label = {[left] $\tc{\top}$}, above of = 1c, fill = black] (1top) {};
\draw[preaction={draw, white, line width=3pt}] (bot) -- (1bot);
\draw[preaction={draw, white, line width=3pt}] (a) -- (1a);
\draw[preaction={draw, white, line width=3pt}] (b) -- (1b);
\draw[preaction={draw, white, line width=3pt}] (c) -- (1c);
\draw[preaction={draw, white, line width=3pt}] (top) -- (1top);
\end{tikzpicture}
\end{array}
$$
\end{example}

Lastly, we close this section by showing that the terms for C-algebras admit a ``disjunctive'' normal form, which is largely the consequence of the pair of identities \eqref{eq:leftdist} and \eqref{eq:paradist}.
Towards this, we dispense with some definitions.
Fix $X=\{x_i: i\in \mathbb{Z}^+\}$ a denumerable set of formal variables, and let $\m{T}(X)$ denote the absolutely free algebra over the language $\tau = \langle \cdot,+,\nc{} , \mathcal{C}\rangle$, where $\mathcal{C}$ is a (possibly empty) set of constants.
A term $t\in T(X)$ is called: a \emph{literal} if it is a (negated) variable or a (negated) constant, i.e., $t = x'$ or $t=x$ from some \emph{base} $x\in X$, or $t=\mathrm{c}'$ or $t=\mathrm{c}$ for some \emph{base} $\mathrm{c}\in \mathcal{C}$; a \emph{monomial} if it is a nonempty product of literals, i.e., $t=\ell_1\cdots \ell_n$ where literals $\ell_1,\ldots,\ell_n$ ($n\geq 1$) are literals.\footnote{Since we will ultimately be interpreting this in C-algebras, where $\cdot$ and $+$ are associative operations, we abuse notation by omitting grouping symbols, and implicitly include all  associated forms of products.}  
Finally, a term is in \emph{disjunctive normal form} (\emph{DNF}) if it is a sum of monomials.

\begin{proposition}\label{t:normalform}
Terms can be written in DNF for i-semigroups satisfying both \ref{eq:leftdist} and \ref{eq:paradist}.
Moreover, for any term $t$ and monomial $m$, the product $t\cdot m$ can be written in a DNF in which each summand is some monomial of the form $s\cdot m$.
\end{proposition}
\begin{proof}
    Let $D\subseteq T(X)$ be the set of all terms that admit a DNF modulo the theory of i-semigroups satisfying the identities \eqref{eq:leftdist} and \eqref{eq:paradist}.
    We first show that $D$ is closed under products. Let $c,d\in D$, and without loss of generality, assume they are in DNF, i.e., $c=\sum_{i\in I} c_i$ and $d=\sum_{j\in J} d_j$ where $c_i,d_j$ are monomials, for some finite initial segments of $I,J$ of the positive integers. 
    We proceed by induction on the number $n=|I|$ of summands in the DNF for $c$. 
    If $n=1$ then $c=c_1$ is a monomial, and from repeatedly applying \eqref{eq:leftdist} it is immediate that 
    $
    cd \approx \sum_{j\in J}c_1d_j, 
    $ 
    which is in DNF as products of monomials $c_1d_j$ are also monomials. 
    So suppose the claim holds for $n\geq 1$, and $|I|=n+1$. 
    Then $c = c_0 + \bar c$ where $c_0$ is a monomial and $\bar c$ a term in DNF with $n$-many summands. 
    Using \eqref{eq:paradist}, we have
    \begin{equation}\label{eq:I1}\tag{I1}
    cd = (c_0+ \bar c) d \approx c_0d + c_0'\bar cd.
    \end{equation}
    Now, $c_0d$ admits a DNF by the induction hypothesis, so it suffices to show $c_0'\bar cd $ does as well. 
    Since $c_0$ is a monomial, $c_0' = \sum_{k\in K} \ell_k$ for some literals $\ell_1,\ldots,\ell_{|K|}$. 
    As $\bar c$ is in DNF with $n$-many summands, by the induction hypothesis $\bar c d$ admits a DNF, so it suffices to show that $c_0'\bar d$ admits DNF, where $\bar d := \bar c d$. 
    This is again easily verified by induction on $|K|$. 
    Indeed, if $|K|=1$ then $c_0'$ is a monomial, and thus $c_0'a$ admits DNF as we have shown above. 
    For the inductive step, suppose $c_0=ab$ is the product of two monomials $a,b$. 
    By the induction hypothesis, $a'\bar d$ and $b'\bar d$ admit a DNF. 
    Note that, since $a$ is a monomial, so too does $a\cdot b'\bar d$ admit a DNF.
    Now, using the De~Morgan laws and \eqref{eq:paradist}, we observe
    \begin{equation}\label{eq:I2}\tag{I2}
    c_0'\bar d 
    = (ab)'\bar d 
    \approx (a' + b')\bar d
    \approx a'\bar d + ab'\bar d.
    \end{equation}
    Since both $a'\bar d$ and $ab'\bar d$ admit a DNF, so too must $c_0'\bar d$. 
    This completes the claim.
     
    We now argue that $D=T(X)$.
    Since each variable is a monomial, we have $X\subseteq D$.
    To conclude that $D=T(X)$, then, it suffices to show $D$ is closed under the operations.
    Clearly it is closed under $+$, and the arguments above verify closure under $\cdot$.
    As for $'$, observe $c' = (\sum_{i\in I}c_i)' \approx \prod_{i\in I}c_i'$. But each $c_i'$ admits a DNF since $c_i$ is a monomial. 
    As we have already shown that $D$ is closed under binary products, it must be closed under all finite nonempty products, and thus $c'$ must admit a DNF.

    For the second claim, fix $t$ a term and $m$ a monomial. 
    By the above, $t$ admits a DNF $c$, while $d:=m$ is already in DNF.
    Observe from inductive steps \eqref{eq:I1} and \eqref{eq:I2} above for reducing $c\cdot d$ to a DNF, each summand is a product whose right-most factor is $d$. 
    As this property remains invariant at each step, it follows that the result for $t\cdot m$ is such that each summand is a monomial whose right-most factor is $m$.
\end{proof}

We now show that the DNF for (unital) C-algebras can be refined further by simplifying the monomial summands.
On the one hand, due to idempotency and \ref{eq:leftreg}, any monomial who contains duplicate copies of some literal is equivalent to the monomial with the right-most copy deleted.
In this way, it is clear that any monomial is equivalent to one in which each literal appears at most once. 
The next lemma will be useful for reducing those monomials which contain both a variable and its negation as literals.
\begin{lemma}\label{t:skeletal iden}
    C-algebras satisfy the identities (i) $\fc{x}y \approx \fc{x}$, (ii) $\fc{xy}\approx x\fc{y}$, and (iii) $xyx' \approx x\fc{y}$.
\end{lemma}
\begin{proof}
    The first identity follows via \eqref{eq:divis} and \eqref{eq:leftabs}$'$: $\fc{x}y := xx'y \approx x(x' + x'y)\approx x(x') \approx \fc{x}$.
    The second identity is more readily verified in the algebra $\m{MK}$. 
    Clearly the equality holds when $x\in \{0,\ee\}$, since in such case $\fc{x}=x$ and $x$ is multiplicative left-absorbing. On the other hand, the equality holds for $x=1$ since it is multiplicatively identity neutral.
    Hence the identity holds for C-algebras as they are the variety generated by the constant-free reduct of $\m{MK}$. 
    The third identity follows from \ref{eq:leftreg} and (ii): 
    $\fc{xy}\approx\fc{xyx}\approx xy\fc{x}:= xyxx' \approx xyx'.$
\end{proof}

Call a monomial $m$ \emph{linear} if it contains no constants and each variable appears at most once as a subterm in $m$. 
For example, for a variable $x\in X$, $\fc{x}:=x\cdot x'$ is a monomial but is not linear.
Call a monomial \emph{skeletal} if it is $0$ ($:=1'$) or of the form $\fc{x}$ or $s\fc{x}$, where $x\in X$ and $sx$ is a linear monomial (i.e., $s$ is a linear monomial containing no occurrence of $x$ as a subterm).
A monomial will be called \emph{reduced} if it is either a constant, linear, or skeletal. 
Finally, we say a term is in \emph{reduced} DNF if it is in DNF where every monomial present as a summand is reduced.
Those terms in reduced DNF in which every summand is a skeletal monomial will be called a \emph{skeletal terms}.

\begin{corollary}\label{t:reducednormalform}
    Terms in (unital) C-algebras can be written in reduced DNF. 
    Moreover, if a term $t$ satisfies $t\approx \fc{t}$, then $t$ can be written as a skeletal term.
\end{corollary}
\begin{proof}
    By \Cref{t:normalform}, it suffices to show that, modulo the theory of (unital) C-algebras, each monomial is equivalent to a reduced monomial.
    First note that, in the case of unital C-algebras, since $1$ is neutral for $\cdot$, if a monomial $m$ contains the constant $1$ as a subterm, then either $m=1$ or else $m$ is equal to the monomial obtained by deleting each occurrence of $1$. 
    On the other hand, if $m$ contains $0$ ($:=1'$) as a subterm, then either $m=0$, $m=0\cdot \bar m$ for some monomial $\bar m$, or it contains $\ell \cdot 0$ as a subterm; in the first case $m$ is already reduced, in the second $m$ equals $0$ by \Cref{t:skeletal iden}(i) since $0=\fc{0}$, and in third case $m$ is equal to the monomial obtained by replacing any subterm $\ell\cdot  0$ by $\fc{x}$, where $\ell\in \{x,x'\}$, via \Cref{t:unitcoh}. 
    In this way, $m$ is either a (negated) constant or equal to a constant-free monomial;  
    it remains to be shown the latter can be reduced.
    
    So suppose $m$ is a constant-free monomial.
    As we have already described, via idempotency and \ref{eq:leftreg}, $m$ can be reduced to a monomial in which no literal occurs more than once.
    If none of those literals share the same base variable, then the resulting monomial is linear.
    Otherwise, $m$ contains two distinct literals sharing the same base variable. 
    Let $\{\ell,\ell'\}=\{x,x'\}$ be a witness of minimal position in $m$; i.e., $m=\bar{m}\ell'\cdots$ where $\bar{m}$ is a linear monomial containing $\ell$.
    Then its subterm $\ell'\cdots$ may be replaced by $\fc{x}$ via \ref{eq:leftreg} and \Cref{t:skeletal iden}(i), so $m\approx \bar{m}\fc{x}$.
    If the right-most literal in $\bar m$ is $\ell$, then $\ell$ may be deleted from $\bar{m}\fc{x}$ since $\ell\fc{x}\approx \fc{x}$ (\Cref{t:unitcoh}), resulting in a reduced monomial.
    Otherwise, $\bar m = s\bar{\ell}$, for some linear monomial $s$, containing $\ell$, and $\bar{\ell}\in\{y,y'\}$ some other literal. By \Cref{t:skeletal iden}(ii,iii) and \ref{eq:leftreg}, 
    $m = s\bar\ell\fc{x}
    \approx s\bar\ell\fc{\ell}
    \approx \fc{s\bar\ell\ell}
    \approx \fc{s\bar\ell}
    \approx s\fc{y}$.
    By the assumptions on $\bar{m}$, the minimal position of $\ell,\ell'$, and the fact that $x\neq y$, it follows that $sy$ must be linear, hence $s\fc{y}$ is reduced.
\end{proof}

\subsection{The Green's preorders}

Let $\str{A, \cdot}$ be a band. As is well-known \cite[Ch. 2]{Grillet} we can define the following binary relations on $A$, letting for any $a,b \in A$:
\begin{eqnarray*}
    a \leq_L b&:=&ab = a \\
     a \leq_R b&:=&ba = a \\
     a \leq_D b&:=&aba = a \\
     a \leq_H b&:=&ab = a = ba.
\end{eqnarray*}
All these relations are preorders on $A$, and ${\leq_H} = {\leq_L} \cap {\leq_R}$ is a partial order. They are collectively known as \emph{Green's preorders} on the band $\langle A, \cdot \rangle$, and are respectively called the \emph{left, right}, and \emph{natural preorders} and the \emph{natural partial order} on $\langle A, \cdot \rangle$. Observe that in a left-regular band ${\leq_L} = {\leq_D}$, so we only have three Green's preorders to consider.
Moreover, a simple consequence of left-regularity is that $\leq_L$ is compatible with $\cdot$ from both sides, i.e., 
$$a\leq_L b \quad\implies\quad ca \leq_L cb \text{ and } ac \leq_L bc. $$ 
Of course, the mirrored notions also hold for right-regular structures.

In any left-regular double band, each of the reducts $\str{A, \cdot}$ and $\str{A, +}$ has its associated Green's preorders; we denote them as ${\leq_L^{\cdot}},{\leq_R^{\cdot}}$, $\leq_H^{\cdot}$, ${\leq_L^{+}}, {\leq_R^{+}}$, $\leq_H^{+}$, where the notation is self-explanatory.

Recall that, if $\alga=\str{A, \cdot, +, {}'}$ is a C-algebra, then $\str{A, \cdot, +}$ is a left-regular double band. Also, observe that the order $\leq_+$ defined at the end of the previous subsection is nothing but $(\leq_R^{+})^{-1}$. Consistent with previous work on the subject, we favour the former notation.




\section{From Kleene lattices to McCarthy algebras: A preview}\label{uvapassa}

This section will be devoted to the interplay between two constructions, jointly bridging the varieties of McCarthy algebras and of Kleene lattices. The first construction allows one to extract a McCarthy algebra out of an arbitrary Kleene lattice. The second construction partially reverses the preceding one. Namely, it reveals the existence of a Kleene-type partial ordering within an arbitrary McCarthy algebra -- in general, however, it does not convert such an algebra into a Kleene lattice, but only into a super-paraorthomodular poset. Still, it holds true that any Kleene lattice can be obtained from some McCarthy algebra via this construction. As we will see in the next sections, this lays the groundwork for proving that the category of Kleene lattices is equivalent to a subcategory of the category of McCarthy algebras.

\subsection{From Kleene lattices to McCarthy algebras}

We introduce a \emph{translation}, due to Nishimura and Ohya \cite{Nishi}, that recovers the McCarthy product and sum as definable term-operations on a Kleene lattice. 
There, it is observed that the term-defined operation $x\cdot^{\m{SK}} y: = (x\land x')\vee (x\land y)$, over the $3$-element Kleene lattice $\m{SK}$, coincides with the product $\cdot^{\m{MK}}$ of the $3$-element McCarthy algebra $\m{MK}$.

Since $\m{SK}$ generates the variety of Kleene lattices, the following is immediate.

\begin{theorem}\label{thm:4}
Let $\mathbf{K}=\str{K,\land, \lor, {}^{'},0,1}$ be a Kleene lattice. Upon defining 
\begin{eqnarray*}
  x\cdot y&:=&(x\land x')\vee (x\land y)\\ 
  x+y&:=&(x\vee x')\land (x\vee y)
\end{eqnarray*}
the structure $\mathcal{M}(\mathbf{K})=\str{K,\cdot,+,{}^{'},0,1}$ is a McCarthy algebra.
\end{theorem}
\begin{proof}
    It is easy to verify that the multiplication table for the term-defined operation $\cdot$ over the 3-element Kleene lattice $\mathbf{SK}$ coincides with that of the 3-element $\mathbf{MK}$. 
    Since the involutions coincide between these algebras over the set $\{0,1,\ee\}$, and the term-defined operation $+$ is simply the De Morgan dual of $\cdot$, it is clear that $\mathcal{M}(\mathbf{SK}) = \mathbf{MK}$ is a McCarthy algebra. 
    Since $\mathbf{SK}$ generates the variety of Kleene lattices, and the operations $\cdot$ and $+$ above are term-definable in the signature of Kleene lattices, it follows that these operations satisfy all the identities; i.e., $\mathcal{M}(\mathbf{K})$ is a McCarthy algebra for any Kleene lattice $\mathbf{K}$. 
\end{proof}
    We note that the term operations for $\cdot$ and $+$ as defined in Theorem \ref{thm:4} can be written in a number of equivalent ways due to the distributivity of the lattice operations. For instance, they can be written as \emph{Sasaki product} and \emph{Sasaki sum}, respectively;
    i.e., in a Kleene lattice, $x\cdot y \approx x\land(x' \vee y)$ and $x + y\approx x\vee(x'\land y)$.
    Such operations are significant in the study of quantum logics and orthomodular lattices \cite{Beran}.
    Alternatively, and to anticipate the results later on, we have the following equivalent representation.
    \begin{remark}\label{rem: def of prod}
    Due to distributivity, Kleene lattices satisfy  $x\cdot y = \Fa{x}\vee (x\land y) \approx (\Fa{x}\vee x) \land (\Fa{x}\vee y)\approx x \land (\Fa{x}\vee y)$.
    Consequently, the definitions for multiplication and addition in \Cref{thm:4} can be rewritten as follows:
    $x\cdot y = x \land (\Fa{x}\vee y)$ and 
  $x+y =x\lor (\Ta{x}\land y)$.
    \end{remark}

\subsection{From McCarthy algebras to pseudo-Kleene posets}

A natural question to ask is whether we can uniformly obtain Kleene lattices, or related structures, from McCarthy algebras. 
Is there a way to recapture the original Kleene ordering inside it? Moreover, is it possible to define this order in a way that makes sense for all McCarthy algebras, whether or not they are in the image of the mapping $\mathcal{M}$? The next definitions and theorems address these questions.

At least for the $3$-element algebras, this connection is tight. 
Indeed, consider the relation $\preceq$, over $\m{MK}$, defined via $a\preceq b$ iff $ab=a$ and $b+a = b$. 
The reader may readily verify that $0\preceq \ee \preceq 1$, which is precisely the lattice structure of $\m{SK}$.
This leads us to the following definition.

\begin{definition}\label{cicoria}
    Let $\m A = \str{A,\cdot,+,{}^{'}}$ be an i-band. We define 
    $\preceq\ :=\ \leq_L^{\cdot}\ \cap\ (\leq_L^{+})^{-1}$. 
    That is, for $a,b \in A$, 
    $$a\preceq b \quad\iff\quad ab=a \text{ and } b+a = b.$$
    By $\Or{\m A}$ we denote the structure $\str{A, \preceq,\nc{}}$; we include the constants $0$ and $1$ if $\m A$ is unital.
\end{definition}


\begin{lemma}\label{t:semilat skeleton}
    Let $\m A$ be a McCarthy algebra. 
    \begin{enumerate}
        \item The partial order ${\leq_+}$ is refined by the relation $\preceq$.
        \item When restricted to the semilattice skeleton  $I_{\m A}$, the relations $\leq_+$ and $\preceq$ coincide.
    \end{enumerate}
\end{lemma}
\begin{proof}
As to (1), suppose $a+b = b$ for some elements $a,b$ in a McCarthy algebra. Then $ab = a(a+b) = a$ by \eqref{eq:leftabs} and $b+a = (a+b)+a = a+b = b$ by \eqref{eq:leftreg}${}^\dual$.

    As to (2), note that $\fc{x}\leq_L^{\cdot} a$ for any $a\in A$ via \Cref{t:skeletal iden}(i). So $\fc{x}\preceq a$ iff $a \leq_{L}^+ \fc{x}$. 
    By \eqref{eq:comlocalunits}$'$, $\fc{x} + \fc{y} = \fc{y} + \fc{x}$. 
    By the definitions for $\leq_+$ and $(\leq_L^{+})^{-1}$, it is immediate that $\fc{x}\leq_+ \fc{y}$ iff $\fc{y}\leq_L^+ \fc{x}$, which is equivalent to $\fc{x}\preceq \fc{y}$ by the observation above.
\end{proof}

\begin{lemma}\label{fagiolino}
$\Or{\m A}$ is a (bounded) involutive poset for any (unital) C-algebra $\m A$.
\end{lemma}
\begin{proof}
    $\preceq$ is a preorder since it is an intersection of preorders. 
    To verify antisymmetry, suppose $a\preceq b$ and $b\preceq a$ for some $a,b\in A$. 
    Taken together, this means $a = ab = a + b $ and $b = ba = b +a$. 
    As C-algebras satisfy the identity \eqref{eq:Guz}, we find
    $$a = a + b = ab + ba = ba + ab = b + a = b,$$
    establishing antisymmetry.
    Hence $\preceq$ is a partial order over $A$. 
    That $'$ is order reversing is immediate from the De~Morgan laws:
\begin{align*}
    a\preceq b 
    &\iff ab= a ~\&~ b+a = b &&(\text{Def. of $\preceq$})\\
    &\iff a'+ b' = a' ~\&~ b'\mc a'=b' &&(\text{De~Morgan laws})\\
     &\iff b'\preceq a'. &&(\text{Def. of $\preceq$})
\end{align*}
    
Lastly, boundedness follows from \ref{eq:leftabs} and that $0$ (resp., $1$) is the unit of $+$ (resp., $\cdot$).
That is, as $0 = 0\cdot(0 + a) = 0\cdot a $ and $a + 0 = a$, 
and thus $0\preceq a$. 
Similarly, as $1+ a = 1$ and $a \cdot 1 = a$,
and thus $a\preceq 1$. 
\end{proof}

As we will see, the relation $\preceq$ satisfies some compatibility conditions with respect to multiplication and addition.
\begin{lemma}\label{t: prec-compat}
    Let $\m A$ be a C-algebra and fix $a,b,c\in A$. Then $\preceq$ is compatible with left multiplication and left addition, i.e., $a\preceq b$ implies $ca\preceq cb$ and $c+a\preceq c+b$. Moreover:
    \begin{enumerate}
        \item\label{item: 2 prec-compat} $ab\preceq a \preceq a+c$. 
        \item\label{item: 3 prec-compat} $c\preceq a$ and $c\preceq b$ implies $c\preceq ab$. Dually, $a,b\preceq c$ implies $a+b\preceq c$.
    \end{enumerate}
\end{lemma}
\begin{proof}
    For the first claim, suppose $a\preceq b$, i.e., $ab = a$ and $b+ a = b$. 
    Clearly $ca\cdot cb = ca$ by \eqref{eq:leftreg}. 
    On the other hand, $cb + ca= c(b+a) = cb$ by \eqref{eq:leftdist} and the fact that $b+ a=b$. 
    Hence $ca\preceq cb$.
    That $c+a \preceq c+b$ holds is established dually.

    For \cref{item: 2 prec-compat}, observe that $ab\cdot a = ab$ and $(a+c) +a = a+c$ follow from \eqref{eq:leftreg} and its dual, while $a + ab = a$ and $a(a+c) = a$ follow from \eqref{eq:leftabs}.
    Hence $ab\preceq a$ and $a\preceq a +c$.

    For \cref{item: 3 prec-compat}, suppose $c\preceq a$ and $c\preceq b$. 
    On the one hand, we have $cab = cb = c$ since $ca =c=cb$.
    On the other hand, we find
    \begin{align*}
        ab + c 
        &= (a+c)(a' + b + c) &&\eqref{eq:paradist}^\dual\\
        &= a(a'+b) &&(\text{since $a +c=a$ and $b + c = b$})\\
        &= ab &&\eqref{eq:divis}.
    \end{align*}
    Hence $c\preceq ab$.
    That the dual claim holds is a consequence of \cref{item: 3 prec-compat} since $'$ is order reversing for $\preceq$ (\Cref{fagiolino}) and $+$ is the De~Morgan dual of $\cdot$. 
\end{proof}
\noindent Note that $ \preceq$ is not generally compatible with $\cdot$ from the right. In $\mathbf{MK}$, for example, $\varepsilon \preceq 1$ but $\varepsilon \cdot 0 = \varepsilon \npreceq 0 = 1 \cdot 0$.

We respectively denote by $a \land b$ and $a \lor b$ the meet and the join of $a$ and $b$ with respect to the ordering $\preceq$, whenever they exist. 
In general, such meets and joins fail to be term definable. 
In some special cases, however, they may coincide with McCarthy products or sums of the operands. Let us see a couple of situations where this happens.

\begin{lemma}\label{t: commutes to lattice}
    For any C-algebra $\m A$, $\Or{\m A}$ satisfies the following for all $x,y\in A$:
    \begin{enumerate}
        \item\label{item: ab=ba is meet} If $xy = yx$ then $xy = x\land y$; dually, if $x+y = y+x$ then $ x + y = x\vee y$.
        \item $\fc{x} = \Fa{x}$ and $\tc{x} = \Ta{x}$.
    \end{enumerate}
\end{lemma}
\begin{proof}
    Let $a,b\in A$. 
    For the first claim, suppose $ab=ba$.
    Using \Cref{t: prec-compat}\eqref{item: 2 prec-compat}, we have $ab\preceq a$ and $ba\preceq b$, from which $ab\preceq b$ by our assumption $ab = b$. 
    So $ab$ is a lower bound for $a$ and $b$. 
    That it is the greatest lower bound follows immediately from \Cref{t: prec-compat}\eqref{item: 3 prec-compat}.
    Hence $ab = a\land b$. 
    The claim $a+b=b+a$ implies $a+b = a\vee b$ is simply the De~Morgan dual. 
    This completes the first claim.

Using this, second claim is immediate since $x\cdot x' \approx x'\cdot x$ holds for C-algebras, it follows that $\fc{x}:= x\cdot x' = x\land x'$. 
Dually, $\tc{x}:=x+x'= x\vee x'$.
\end{proof}

\begin{theorem}\label{t: Mc is PK}
    $\Or{\m A}$ is a (bounded) pseudo-Kleene poset for any (unital) C-algebra $\m A$.
\end{theorem}
\begin{proof}
    In light of \Cref{fagiolino} and \Cref{t: commutes to lattice}, it remains to show that $\Or{\m A}$ satisfies \eqref{eq:kr}. 
    This is immediate since $\Fa{x}=\fc{x}$ and $\Ta{y}=\tc{y}$, and terms of the form $\fc{x}$ (resp., $\tc{y}$) are absorbing as the left argument for multiplication $\cdot$ (resp., addition), hence $\Fa{x}=\fc{x}\preceq \tc{y}=\Ta{y}$.
\end{proof}

However, the bounded pseudo-Kleene posets that arise from Theorem \ref{t: Mc is PK} are not always lattice-ordered (see \Cref{ex:non-lattice}).
Even when $\preceq$ is lattice-ordered, $\Or{\m A}$ may fail to be a Kleene lattice (see \Cref{melagrana10}).
\begin{example}\label{melagrana10}
Consider the $10$-element McCarthy algebra $\mathit{N}_5[\m 2]$ from \Cref{ex: 10elm}.
We display the $\preceq$-order in the figure below.
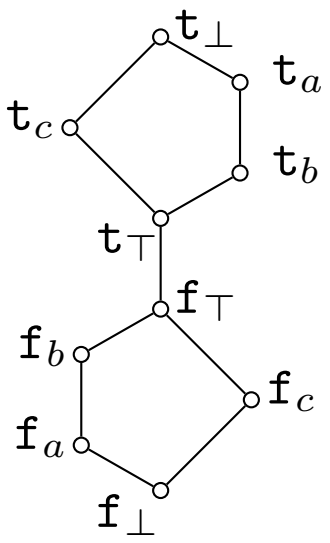
\begin{center}
\begin{tikzpicture}[>=latex,line join=bevel,scale = .3, font = \small, every node/.style={circle, draw, fill=white}, inner sep = 1pt, baseline={(current bounding box.center)}]
\node[label = {[below left] $\fc \bot$}] (bot) at (0,0) {};
\node[label = {[right] $\fc \top$}] (top) at (0,4) {};
\node[label = {[left] $~\fc a$}] (a) at (-1.75,1){};
\node[label = {[left] $~\fc b$}] (b) at (-1.75,3){};

\node[label = {[right] $\fc c$}] (c) at (2,2){};
\draw (bot) -- (a) -- (b) -- (top) -- (c) -- (bot);
\node[label = {[below left] $\tc \top$}] (1bot) at (0,6) {};
\node[label = {[right] $\tc \bot$}] (1top) at (0,10) {};
\node[label = {[right] $~\tc b$}] (1a) at (1.75,7){};
\node[label = {[right] $~\tc a$}] (1b) at (1.75,9){};

\node[label = {[left] $\tc c$}] (1c) at (-2,8){};
\draw (top) -- (1bot) -- (1a) -- (1b) -- (1top) -- (1c) -- (1bot);
\end{tikzpicture}
\end{center}
Observe that $\mathit{N}_5[\m 2]$ is lattice-ordered but non-modular, and therefore is not a Kleene lattice as it fails lattice distributivity.
\end{example}


\begin{example}\label{ex:non-lattice}
Consider the subalgebra $\m{N}$ of the McCarthy algebra $\prod_{i=1}^4\m{MK}$ generated by the set $X=\{a,b,c,d\}$, where $a=(\ee,1,0,0)$, $b=(1,\ee,0,0)$, $c=(1,1,\ee,0)$, and $d=(1,1,0,\ee)$. 
$\m{N}$ has $47$ elements, and the poset $\Or{\m{N}}$ is shown below.\footnote{The generation of $\m{N}$ from $X$ and the poset $\Or{\m{N}}$ were computed by the aid of Python. See \cite{StJgit}.} 
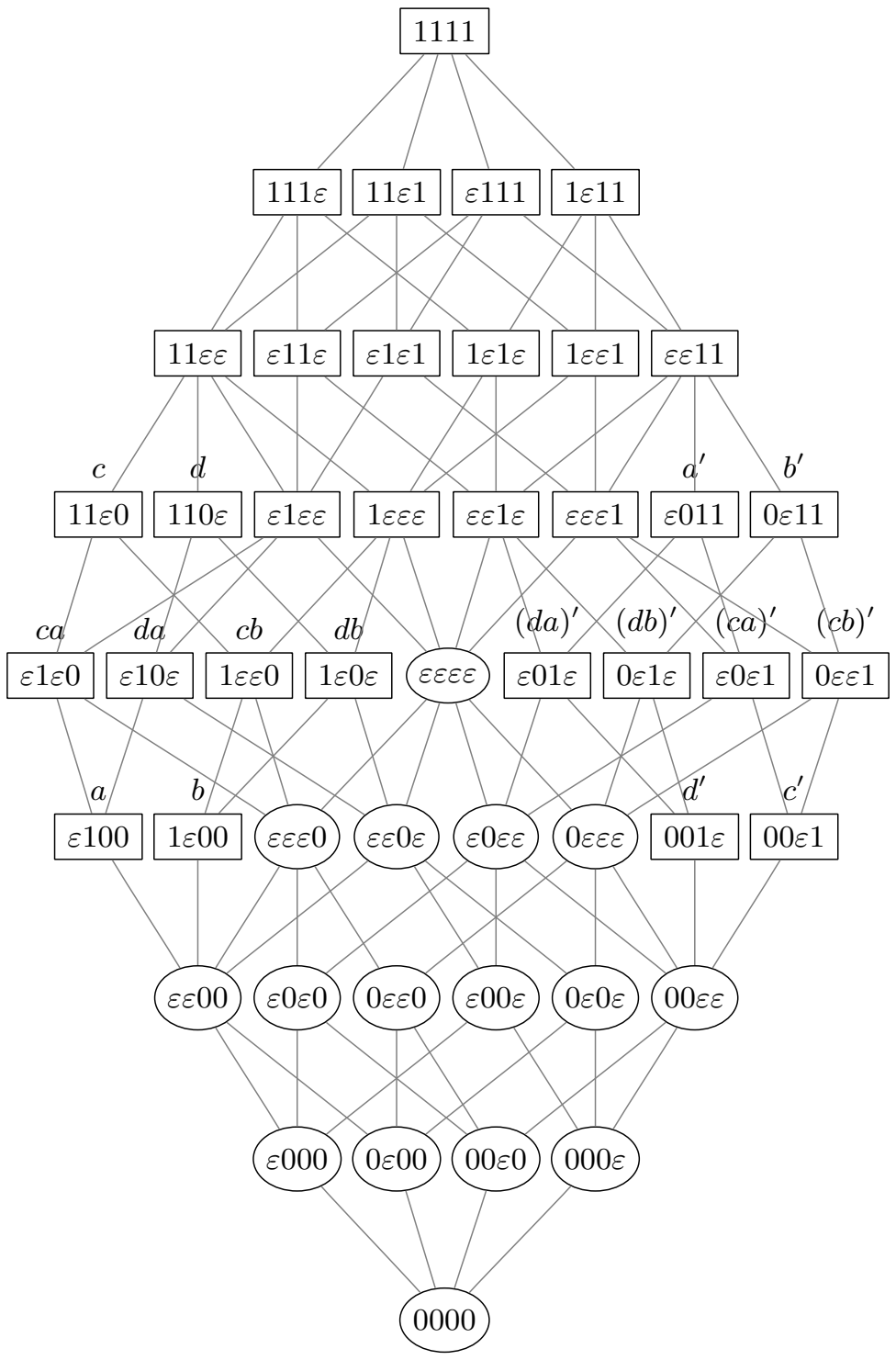
\begin{center}
\scalebox{.7}{
\begin{tikzpicture}[>=latex,line join=bevel,scale = 1, font = \footnotesize]
\node (0) at (106.5bp,99.5bp) [draw=black,ellipse,inner xsep=0mm, label = $ $] {$0\ee\ee0$};
  \node (6) at (106.5bp,52.5bp) [draw=black,ellipse,inner xsep=0mm, label = $ $] {$0\ee00$};
  \node (43) at (135.5bp,52.5bp) [draw=black,ellipse,inner xsep=0mm, label = $ $] {$00\ee0$};
  \node (1) at (63.5bp,193.5bp) [draw=black,rectangle, label = $ cb$] {$1\ee\ee0$};
  \node (18) at (77.5bp,146.5bp) [draw=black,ellipse,inner xsep=0mm, label = $ $] {$\ee\ee\ee0$};
  \node (41) at (48.5bp,146.5bp) [draw=black,rectangle, label = $ b$] {$1\ee00$};
  \node (2) at (77.5bp,52.5bp) [draw=black,ellipse,inner xsep=0mm, label = $ $] {$\ee000$};
  \node (38) at (120.5bp,5.5bp) [draw=black,ellipse,inner xsep=0mm,label = $ $] {$0000$};
  \node (3) at (164.5bp,334.5bp) [draw=black,rectangle, label = $ $] {$1\ee11$};
  \node (16) at (193.5bp,287.5bp) [draw=black,rectangle, label = $ $] {$\ee\ee11$};
  \node (33) at (135.5bp,287.5bp) [draw=black,rectangle, label = $ $] {$1\ee1\ee$};
  \node (34) at (164.5bp,287.5bp) [draw=black,rectangle, label = $ $] {$1\ee\ee1$};
  \node (4) at (48.5bp,99.5bp) [draw=black,ellipse,inner xsep=0mm, label = $ $] {$\ee\ee00$};
  \node (5) at (193.5bp,240.5bp) [draw=black,rectangle, label = $ a'$] {$\ee011$};
  \node (35) at (150.5bp,193.5bp) [draw=black,rectangle, label = $(da)' $] {$\ee01\ee$};
  \node (36) at (208.5bp,193.5bp) [draw=black,rectangle, label = $ (ca)'$] {$\ee0\ee1$};
  \node (7) at (77.5bp,99.5bp) [draw=black,ellipse,inner xsep=0mm, label = $ $] {$\ee0\ee0$};
  \node (8) at (19.5bp,146.5bp) [draw=black,rectangle, label = $a$] {$\ee100$};
  \node (9) at (222.5bp,240.5bp) [draw=black,rectangle, label = $ b'$] {$0\ee11$};
  \node (32) at (237.5bp,193.5bp) [draw=black,rectangle, label = $ (cb)'$] {$0\ee\ee1$};
  \node (39) at (179.5bp,193.5bp) [draw=black,rectangle, label = $ (db)'$] {$0\ee1\ee$};
  \node (10) at (77.5bp,334.5bp) [draw=black,rectangle, label = $ $] {$111\ee$};
  \node (31) at (48.5bp,287.5bp) [draw=black,rectangle, label = $ $] {$11\ee\ee$};
  \node (40) at (77.5bp,287.5bp) [draw=black,rectangle, label = $ $] {$\ee11\ee$};
  \node (11) at (164.5bp,52.5bp) [draw=black,ellipse,inner xsep=0mm, label = $ $] {$000\ee$};
  \node (12) at (5.5bp,193.5bp) [draw=black,rectangle, label = $ ca$] {$\ee1\ee0$};
  \node (13) at (92.5bp,193.5bp) [draw=black,rectangle, label = $ db$] {$1\ee0\ee$};
  \node (22) at (106.5bp,146.5bp) [draw=black,ellipse,inner xsep=0mm, label = $ $] {$\ee\ee0\ee$};
  \node (14) at (135.5bp,334.5bp) [draw=black,rectangle, label = $ $] {$\ee111$};
  \node (42) at (106.5bp,287.5bp) [draw=black,rectangle, label = $ $] {$\ee1\ee1$};
  \node (15) at (193.5bp,99.5bp) [draw=black,ellipse,inner xsep=0mm, label = $ $] {$00\ee\ee$};
  \node (44) at (164.5bp,240.5bp) [draw=black,rectangle, label = $ $] {$\ee\ee\ee1$};
  \node (45) at (135.5bp,240.5bp) [draw=black,rectangle, label = $ $] {$\ee\ee1\ee$};
  \node (17) at (19.5bp,240.5bp) [draw=black,rectangle, label = $ c$] {$11\ee0$};
  \node (19) at (164.5bp,146.5bp) [draw=black,ellipse,inner xsep=0mm, label = $ $] {$0\ee\ee\ee$};
  \node (24) at (164.5bp,99.5bp) [draw=black,ellipse,inner xsep=0mm, label = $ $] {$0\ee0\ee$};
  \node (20) at (106.5bp,240.5bp) [draw=black,rectangle, label = $ $] {$1\ee\ee\ee$};
  \node (29) at (121.5bp,193.5bp) [draw=black, ellipse,inner xsep=0mm, label = $ $] {$\ee\ee\ee\ee$};
  \node (21) at (135.5bp,99.5bp) [draw=black,ellipse,inner xsep=0mm, label = $ $] {$\ee00\ee$};
  \node (23) at (120.5bp,381.5bp) [draw=black,rectangle, label = $ $] {$1111$};
  \node (46) at (106.5bp,334.5bp) [draw=black,rectangle, label = $ $] {$11\ee1$};
  \node (25) at (135.5bp,146.5bp) [draw=black,ellipse,inner xsep=0mm, label = $ $] {$\ee0\ee\ee$};
  \node (26) at (77.5bp,240.5bp) [draw=black,rectangle, label = $ $] {$\ee1\ee\ee$};
  \node (28) at (34.5bp,193.5bp) [draw=black,rectangle, label = $ da$] {$\ee10\ee$};
  \node (27) at (222.5bp,146.5bp) [draw=black,rectangle, label = $ c'$] {$00\ee1$};
  \node (30) at (48.5bp,240.5bp) [draw=black,rectangle, label = $ d$] {$110\ee$};
  \node (37) at (193.5bp,146.5bp) [draw=black,rectangle, label = $ d'$] {$001\ee$};
  \draw [gray] (0) ..controls (106.5bp,84.978bp) and (106.5bp,66.727bp)  .. (6);
  \draw [gray] (0) ..controls (114.73bp,85.731bp) and (127.44bp,66.008bp)  .. (43);
  \draw [gray] (1) ..controls (67.577bp,179.4bp) and (73.433bp,160.57bp)  .. (18);
  \draw [gray] (1) ..controls (59.132bp,179.4bp) and (52.857bp,160.57bp)  .. (41);
  \draw [gray] (2) ..controls (88.873bp,39.598bp) and (108.92bp,18.618bp)  .. (38);
  \draw [gray] (3) ..controls (172.73bp,320.73bp) and (185.44bp,301.01bp)  .. (16);
  \draw [gray] (3) ..controls (156.27bp,320.73bp) and (143.56bp,301.01bp)  .. (33);
  \draw [gray] (3) ..controls (164.5bp,319.98bp) and (164.5bp,301.73bp)  .. (34);
  \draw [gray] (4) ..controls (56.729bp,85.731bp) and (69.439bp,66.008bp)  .. (2);
  \draw [gray] (4) ..controls (63.477bp,86.88bp) and (92.259bp,64.549bp)  .. (6);
  \draw [gray] (5) ..controls (182.13bp,227.6bp) and (162.08bp,206.62bp)  .. (35);
  \draw [gray] (5) ..controls (197.87bp,226.4bp) and (204.14bp,207.57bp)  .. (36);
  \draw [gray] (6) ..controls (110.58bp,38.395bp) and (116.43bp,19.572bp)  .. (38);
  \draw [gray] (7) ..controls (77.5bp,84.978bp) and (77.5bp,66.727bp)  .. (2);
  \draw [gray] (7) ..controls (92.477bp,86.88bp) and (121.26bp,64.549bp)  .. (43);
  \draw [gray] (8) ..controls (27.729bp,132.73bp) and (40.439bp,113.01bp)  .. (4);
  \draw [gray] (9) ..controls (226.87bp,226.4bp) and (233.14bp,207.57bp)  .. (32);
  \draw [gray] (9) ..controls (211.13bp,227.6bp) and (191.08bp,206.62bp)  .. (39);
  \draw [gray] (10) ..controls (69.271bp,320.73bp) and (56.561bp,301.01bp)  .. (31);
  \draw [gray] (10) ..controls (92.477bp,321.88bp) and (121.26bp,299.55bp)  .. (33);
  \draw [gray] (10) ..controls (77.5bp,319.98bp) and (77.5bp,301.73bp)  .. (40);
  \draw [gray] (11) ..controls (152.78bp,39.515bp) and (131.94bp,18.202bp)  .. (38);
  \draw [gray] (12) ..controls (9.5771bp,179.4bp) and (15.433bp,160.57bp)  .. (8);
  \draw [gray] (12) ..controls (22.624bp,181.8bp) and (60.637bp,158.04bp)  .. (18);
  \draw [gray] (13) ..controls (96.577bp,179.4bp) and (102.43bp,160.57bp)  .. (22);
  \draw [gray] (13) ..controls (80.782bp,180.52bp) and (59.941bp,159.2bp)  .. (41);
  \draw [gray] (14) ..controls (150.48bp,321.88bp) and (179.26bp,299.55bp)  .. (16);
  \draw [gray] (14) ..controls (120.52bp,321.88bp) and (91.741bp,299.55bp)  .. (40);
  \draw [gray] (14) ..controls (127.27bp,320.73bp) and (114.56bp,301.01bp)  .. (42);
  \draw [gray] (15) ..controls (185.27bp,85.731bp) and (172.56bp,66.008bp)  .. (11);
  \draw [gray] (15) ..controls (178.52bp,86.88bp) and (149.74bp,64.549bp)  .. (43);
  \draw [gray] (16) ..controls (193.5bp,272.98bp) and (193.5bp,254.73bp)  .. (5);
  \draw [gray] (16) ..controls (201.73bp,273.73bp) and (214.44bp,254.01bp)  .. (9);
  \draw [gray] (16) ..controls (185.27bp,273.73bp) and (172.56bp,254.01bp)  .. (44);
  \draw [gray] (16) ..controls (178.52bp,274.88bp) and (149.74bp,252.55bp)  .. (45);
  \draw [gray] (17) ..controls (31.218bp,227.52bp) and (52.059bp,206.2bp)  .. (1);
  \draw [gray] (17) ..controls (15.423bp,226.4bp) and (9.567bp,207.57bp)  .. (12);
  \draw [gray] (18) ..controls (85.729bp,132.73bp) and (98.439bp,113.01bp)  .. (0);
  \draw [gray] (18) ..controls (69.271bp,132.73bp) and (56.561bp,113.01bp)  .. (4);
  \draw [gray] (18) ..controls (77.5bp,131.98bp) and (77.5bp,113.73bp)  .. (7);
  \draw [gray] (19) ..controls (149.52bp,133.88bp) and (120.74bp,111.55bp)  .. (0);
  \draw [gray] (19) ..controls (172.73bp,132.73bp) and (185.44bp,113.01bp)  .. (15);
  \draw [gray] (19) ..controls (164.5bp,131.98bp) and (164.5bp,113.73bp)  .. (24);
  \draw [gray] (20) ..controls (95.127bp,227.6bp) and (75.08bp,206.62bp)  .. (1);
  \draw [gray] (20) ..controls (102.42bp,226.4bp) and (96.567bp,207.57bp)  .. (13);
  \draw [gray] (20) ..controls (110.87bp,226.4bp) and (117.14bp,207.57bp)  .. (29);
  \draw [gray] (21) ..controls (120.52bp,86.88bp) and (91.741bp,64.549bp)  .. (2);
  \draw [gray] (21) ..controls (143.73bp,85.731bp) and (156.44bp,66.008bp)  .. (11);
  \draw [gray] (22) ..controls (91.523bp,133.88bp) and (62.741bp,111.55bp)  .. (4);
  \draw [gray] (22) ..controls (114.73bp,132.73bp) and (127.44bp,113.01bp)  .. (21);
  \draw [gray] (22) ..controls (121.48bp,133.88bp) and (150.26bp,111.55bp)  .. (24);
  \draw [gray] (23) ..controls (132.22bp,368.52bp) and (153.06bp,347.2bp)  .. (3);
  \draw [gray] (23) ..controls (109.13bp,368.6bp) and (89.08bp,347.62bp)  .. (10);
  \draw [gray] (23) ..controls (124.87bp,367.4bp) and (131.14bp,348.57bp)  .. (14);
  \draw [gray] (23) ..controls (116.42bp,367.4bp) and (110.57bp,348.57bp)  .. (46);
  \draw [gray] (24) ..controls (149.52bp,86.88bp) and (120.74bp,64.549bp)  .. (6);
  \draw [gray] (24) ..controls (164.5bp,84.978bp) and (164.5bp,66.727bp)  .. (11);
  \draw [gray] (25) ..controls (120.52bp,133.88bp) and (91.741bp,111.55bp)  .. (7);
  \draw [gray] (25) ..controls (150.48bp,133.88bp) and (179.26bp,111.55bp)  .. (15);
  \draw [gray] (25) ..controls (135.5bp,131.98bp) and (135.5bp,113.73bp)  .. (21);
  \draw [gray] (26) ..controls (60.376bp,228.8bp) and (22.363bp,205.04bp)  .. (12);
  \draw [gray] (26) ..controls (66.127bp,227.6bp) and (46.08bp,206.62bp)  .. (28);
  \draw [gray] (26) ..controls (89.218bp,227.52bp) and (110.06bp,206.2bp)  .. (29);
  \draw [gray] (27) ..controls (214.27bp,132.73bp) and (201.56bp,113.01bp)  .. (15);
  \draw [gray] (28) ..controls (30.132bp,179.4bp) and (23.857bp,160.57bp)  .. (8);
  \draw [gray] (28) ..controls (51.624bp,181.8bp) and (89.637bp,158.04bp)  .. (22);
  \draw [gray] (29) ..controls (109.78bp,180.52bp) and (88.941bp,159.2bp)  .. (18);
  \draw [gray] (29) ..controls (132.87bp,180.6bp) and (152.92bp,159.62bp)  .. (19);
  \draw [gray] (29) ..controls (117.13bp,179.4bp) and (110.86bp,160.57bp)  .. (22);
  \draw [gray] (29) ..controls (125.58bp,179.4bp) and (131.43bp,160.57bp)  .. (25);
  \draw [gray] (30) ..controls (60.218bp,227.52bp) and (81.059bp,206.2bp)  .. (13);
  \draw [gray] (30) ..controls (44.423bp,226.4bp) and (38.567bp,207.57bp)  .. (28);
  \draw [gray] (31) ..controls (40.271bp,273.73bp) and (27.561bp,254.01bp)  .. (17);
  \draw [gray] (31) ..controls (63.477bp,274.88bp) and (92.259bp,252.55bp)  .. (20);
  \draw [gray] (31) ..controls (56.729bp,273.73bp) and (69.439bp,254.01bp)  .. (26);
  \draw [gray] (31) ..controls (48.5bp,272.98bp) and (48.5bp,254.73bp)  .. (30);
  \draw [gray] (32) ..controls (220.14bp,181.8bp) and (181.6bp,158.04bp)  .. (19);
  \draw [gray] (32) ..controls (233.13bp,179.4bp) and (226.86bp,160.57bp)  .. (27);
  \draw [gray] (33) ..controls (127.27bp,273.73bp) and (114.56bp,254.01bp)  .. (20);
  \draw [gray] (33) ..controls (135.5bp,272.98bp) and (135.5bp,254.73bp)  .. (45);
  \draw [gray] (34) ..controls (149.52bp,274.88bp) and (120.74bp,252.55bp)  .. (20);
  \draw [gray] (34) ..controls (164.5bp,272.98bp) and (164.5bp,254.73bp)  .. (44);
  \draw [gray] (35) ..controls (146.13bp,179.4bp) and (139.86bp,160.57bp)  .. (25);
  \draw [gray] (35) ..controls (161.87bp,180.6bp) and (181.92bp,159.62bp)  .. (37);
  \draw [gray] (36) ..controls (191.14bp,181.8bp) and (152.6bp,158.04bp)  .. (25);
  \draw [gray] (36) ..controls (212.58bp,179.4bp) and (218.43bp,160.57bp)  .. (27);
  \draw [gray] (37) ..controls (193.5bp,131.98bp) and (193.5bp,113.73bp)  .. (15);
  \draw [gray] (39) ..controls (175.13bp,179.4bp) and (168.86bp,160.57bp)  .. (19);
  \draw [gray] (39) ..controls (183.58bp,179.4bp) and (189.43bp,160.57bp)  .. (37);
  \draw [gray] (40) ..controls (77.5bp,272.98bp) and (77.5bp,254.73bp)  .. (26);
  \draw [gray] (40) ..controls (92.477bp,274.88bp) and (121.26bp,252.55bp)  .. (45);
  \draw [gray] (41) ..controls (48.5bp,131.98bp) and (48.5bp,113.73bp)  .. (4);
  \draw [gray] (42) ..controls (98.271bp,273.73bp) and (85.561bp,254.01bp)  .. (26);
  \draw [gray] (42) ..controls (121.48bp,274.88bp) and (150.26bp,252.55bp)  .. (44);
  \draw [gray] (43) ..controls (131.13bp,38.395bp) and (124.86bp,19.572bp)  .. (38);
  \draw [gray] (44) ..controls (153.13bp,227.6bp) and (133.08bp,206.62bp)  .. (29);
  \draw [gray] (44) ..controls (181.86bp,228.8bp) and (220.4bp,205.04bp)  .. (32);
  \draw [gray] (44) ..controls (176.22bp,227.52bp) and (197.06bp,206.2bp)  .. (36);
  \draw [gray] (45) ..controls (131.42bp,226.4bp) and (125.57bp,207.57bp)  .. (29);
  \draw [gray] (45) ..controls (139.87bp,226.4bp) and (146.14bp,207.57bp)  .. (35);
  \draw [gray] (45) ..controls (147.22bp,227.52bp) and (168.06bp,206.2bp)  .. (39);
  \draw [gray] (46) ..controls (91.523bp,321.88bp) and (62.741bp,299.55bp)  .. (31);
  \draw [gray] (46) ..controls (121.48bp,321.88bp) and (150.26bp,299.55bp)  .. (34);
  \draw [gray] (46) ..controls (106.5bp,319.98bp) and (106.5bp,301.73bp)  .. (42);
\end{tikzpicture}
}
\end{center}
Here, we see that the elements $c,d$ are minimal with respect to being above $\{a,b\}$, and therefore $a\vee b$ does not exist in $\Or{\m{N}}$. In \Cref{t:lattice<46}, we verify that $\m{N}$ is the smallest such algebra for which $\preceq$ is not a lattice-order.
\end{example}
\begin{remark}\label{rem:Nskeleton}
    It is easy to see that the semilattice skeleton $I_{\m{N}}$ from the McCarthy algebra $\m{N}$ in Example~\ref{ex:non-lattice}, indicated by the round nodes, is isomorphic to the semilattice $\prod_{i=1}^4 S_2$, where $S_2$ is the 2-element semilattice chain; i.e., $I_{\m{N}}$ is the semilattice reduct of the $16$-element Boolean algebra.
\end{remark}

\subsection{Sufficient conditions to guarantee a lattice-order}\label{s:nonlatticefacts}
In this subsection we
show that the McCarthy algebra of \Cref{ex:non-lattice} is minimal with respect to $\preceq$ not being a lattice order.
This also allows us to derive a few useful facts which will be important for the last sections of this paper.
\begin{proposition}\label{t:lattice<46}
    If $\m A$ is a finite McCarthy algebra such that $\Or{\m A}$ is not a lattice, then the algebra $\m{N}$ from \Cref{ex:non-lattice} is a homomorphic image of a subalgebra of $\m{A}$.
    Consequently, $\m{N}$ is the smallest McCarthy algebra, up to isomorphism, such that $\preceq$ is not a lattice order. 
\end{proposition}
\begin{proof}
Let $\m A$ be a finite McCarthy algebra of such that $\Or{\m A}$ is not lattice-ordered. 
We will specify a subalgebra $\m{S}\leq \m{A}$ and a homomorphism of $\m{S}$ onto $\m{N}$.

Now, since $x\vee y$ exists in $\Or{\m A}$ iff $x'\land y'$ exists in $\Or{\m A}$, it must be that there are distinct $a,b\in A$ for which $a\vee b$ does not exist in $\Or{\m A}$; i.e., $\{a,b \}$ does not have a least upper bound with respect to $\preceq$. 
Since $\{a,b \}$ has an upper bound (namely the element $1_{\m A}$) and the set $A$ is finite, there must be distinct upper covers $c,d\in A$ for the set $\{a,b\}$. That is, for $x\in \{c,d\}$, $a,b\preceq x$ and, for all $y\in A$, if $a,b\preceq y\preceq x$ then $y = x$.
Consequently, the meet $c\land d$ cannot exist in $\m A$ either, as $a$ and $b$ must be lower covers for $\{c,d\}$; i.e., it holds that for $x\in \{a,b\}$ and $y\in A$, if $x\preceq y\preceq c,d$ then $y = x$.
Moreover, from these properties, as a consequence of \Cref{t: prec-compat}(\ref{item: 2 prec-compat},\ref{item: 3 prec-compat}), it follows that on the one hand, $cd=c$ and $dc = d$, while on the other hand $a+b=a$ and $b+a = b$.  
Indeed, for $\{u,v\}=\{c,d\}$ $uv\preceq u$ is always the case, and $x\preceq uv$ since $x\preceq u$ and $x\preceq b$; $a,b\preceq uv\leq u$ and hence $uv=u$ by the upper covering condition on $u$. 
Similarly, for $\{x,y\}=\{a,b\}$, $x\preceq x +y$ is always the case, while $x+y\preceq u$ since $x\preceq u$ and $y\preceq u$, and hence $x + y = x$ by lower covering condition on $x$.

Clearly, the elements of the set $X:=\{a,b,c,d\}$ must be pairwise distinct. 
Moreover, the subalgebra $\m S = \mathrm{Sg}_{\m A}(X)$ is such that $\Or{\m S}$ is not lattice-ordered. 

Recall that the variety of McCarthy algebras is generated as a quasivariety by the 3-element McCarthy algebra $\m{MK}$ \cite[Thm. 5.26]{BSt2025}. 
Therefore, every McCarthy algebra must be isomorphic to a subalgebra of a direct product of copies of $\m{MK}$. 
Without loss of generality, we may assume $\m S \leq \prod_{i\in I} \m{MK}$ for some index set $I$.
As $\m S \leq \prod_{i\in I} \m{MK}$, each element $x\in S$ can be represented as a tuple $(x_i)_{i\in I}$, where $x_i\in \{0,1,\ee\}$ for each $i\in I$. 
For each $x\in S$ and $p\in \{0,1,\ee \}$, we define a subset of $I$, called the \emph{$p$-support} of $x$, via $x^{(p)}:=\{i\in I: x_i = p \}$.
We claim that the $1$-supports of $c$ and $d$ must coincide and, dually, the $0$-supports of $a$ and $b$ must coincide. 
Indeed, since $c=cd$ it follows that, for each $i\in I$, $c_id_i=c_i$ and thus $c_i=1$ implies so too $d_i=1$; i.e., $c^{(1)}\subseteq d^{(1)}$. For the same reason, $d^{(1)}\subseteq c^{(1)}$ since $dc=d$.
Dually, it follows that $a^{(0)}=b^{(0)}$ as $a+b=a$ and $b+a=b$.

Now, since $a$ and $b$ are incomparable but have identical $0$-supports, $a_i = \ee$ and $b_i=1$ for some $i\in I$ since $b\not\preceq a$, and $a_j = 1$ and $b_j=\ee$ for some $j\in I$ since $a\not\preceq b$. 
It follows then that $c_i=d_i=1$ and $c_j=d_j=1$ since $c$ and $d$ are upper bounds for $\{a,b\}$.
Similarly, since $c$ and $d$ are incomparable but have identical $1$-supports, $c_k = \ee$ and $d_k=0$ for some $k\in I$ since $d\not\preceq c$, and $c_l = 0$ and $d_l=\ee$ for some $l\in I$ since $c\not\preceq d$. 
It follows then that $a_k=b_k=0$ and $a_l=b_l=0$ since $a$ and $b$ are lower bounds for $\{c,d\}$.
Clearly the indices from $J=\{i,j,k,l\}$ must be pairwise distinct, and so $|J| = 4$. 

Finally, consider projection homomorphism $p_J: \prod_{i\in I}\m{MK} \to \prod_{i=1}^4\m{MK}$ with the indices assigned via $(i,j,k,l) \mapsto (1,2,3,4)$. In this way, 
\begin{align*}
    p_J(a)&=(\ee,1,0,0)\\
    p_J(b)&=(1,\ee,0,0)\\
    p_J(c)&=(1,1,\ee,0)\\
    p_J(d)&=(1,1,0,\ee)
\end{align*}
The restriction of this map $p_J{\restriction} A: \m S\to \m{N}$ is surjective since $p_J$ maps the generators $\{a,b,c,d \}$ of $\m A$ to the generators of $\m{N}$.
Therefore, $\m{N}$ is a homomorphic image of $\m{S}\leq\m{A}$.
\end{proof}

\begin{corollary}\label{t:sufficent lattice}
    Let $\m A$ be a finite McCarthy algebra. 
    If the semilattice skeleton $I_{\m A}$ has less than $|I_{\m{N}}|=16$ elements, then $\Or{\m C}$ is a lattice for every member  $\m{C}\in \mathsf{HS}(\m{A})$.
\end{corollary}
\begin{proof}
    It suffices to show that $|I_{\m C}|\leq |I_{\m A}|$. 
    Suppose $\m{C}$ is a homomorphic image of some subalgebra $\m{B}\leq \m{A}$. 
    Clearly, $|I_{\m B}|\leq |I_{\m A}|$ since $I_{\m{B}}\subseteq I_{\m{A}}$.
    We show that $|I_{\m C}|\leq |I_{\m B}|$.
    Let $h$ be the surjective homomorphism from $\m B$ to $\m C$, and let $\fc{c}\in I_{\m{C}}$.
    Then there exists $b\in B$ such that $h(b)=\fc{c}$. 
    As $h$ is a homomorphism, $h(\fc{b})=h(bb')=h(b)h(b)'=\fc{h(b)}=\fc{\fc{c}}=\fc{c}$, where the last equality follows from \Cref{t:unitcoh}.
    Consequently, $I_{\m{C}}$ is contained (in fact, equal to) $h[I_{\m{B}}]$. 
    Hence, $|I_{\m{C}}| \leq |h[I_{\m{B}}]| \leq  |I_{\m{B}}|$.

    Since $|I_{\m C}|\leq |I_{\m A}|<16$, the algebra $\m{N}$ cannot be a subalgebra of $\m{C}$. 
    Therefore $\Or{\m C}$ must be a lattice by \Cref{t:lattice<46}.
\end{proof}

The previous results have important consequences for free $2$-generated McCarthy algebras, to be used later in the paper.

\begin{proposition}\label{t:F2skeleton}
The semilattice skeleton of the free $2$-generated McCarthy algebra $\mathbf{F}(x,y)$ consists of $8$ elements, with their order depicted below.
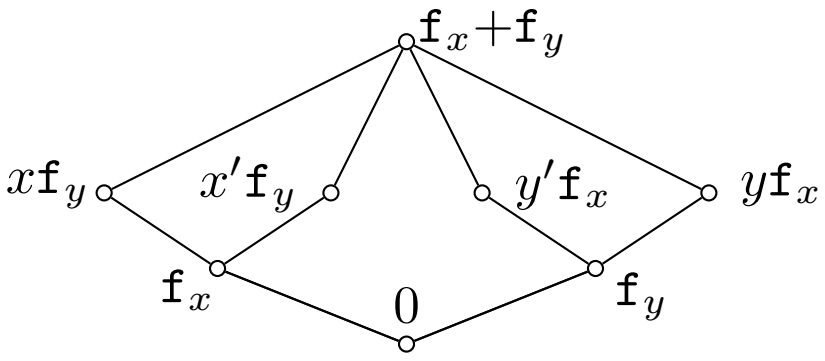
\begin{center}
\begin{tikzpicture}[>=latex,line join=bevel,scale = .5, font = \small, every node/.style={circle, draw, fill=white}, inner sep = 1pt, baseline={(current bounding box.center)}]
\node[label = {[above] $0$}] (bot) at (0,0) {};
\node[label = {[below left] $\fc{x}$}] (fx) at (-2.5,1) {};
\node[label = {[left] $x\fc{y}$}] (xfy) at (-4,2) {};
\node[label = {[left] $x'\fc{y}~$}] (x'fy) at (-1,2) {};
\node[label = {[below right] $~\fc{y}$}] (fy) at (2.5,1){};
\node[label = {[right] $~y\fc{x}$}] (yfx) at (4,2) {};
\node[label = {[right] $~y'\fc{x}$}] (y'fx) at (1,2) {};
\node[label = {[right] $\fc{x}{+}\fc{y}$}] (top) at (0,4) {};
\draw (bot) -- (fx) -- (xfy) -- (top) ;
\draw (bot) -- (fx) -- (x'fy) -- (top) ;
\draw (bot) -- (fy) -- (yfx) -- (top) ;
\draw (bot) -- (fy) -- (y'fx) -- (top) ;
\end{tikzpicture}
\end{center}
\end{proposition}
\begin{proof}
Recall that the semilattice skeleton $I_{\m A}$ of a McCarthy algebra $\m A$ is the collection of all elements of the form $\fc{a}$, for $a\in A$. 
By \Cref{t:reducednormalform}, a term $t\in F(x,y)$ satisfying $t= \fc{t}$ must be expressible as a sum of skeletal monomials. 
Recall that a skeletal monomial is either $0$, or else of the form $\fc{a}$ or $s\fc{a}$, where $a\in \{x,y\}$ and $sa$ is a linear monomial.
In the last case, as $x,y$ are the only variables and $sa$ is linear, it must be that $s\in \{b,b'\}$ where $\{a,b\}=\{x,y\}$. 
Hence, the set $S$ of skeletal monomials consists of exactly $7$ elements: $0$, $\fc{x}$, $\fc{y}$, and the $4$ of the form $\bar b\fc{a}$ where $\{a,b\}=\{x,y\}$ and $\bar b \in \{b,b'\}$.

We verify that $I:=I_{\m{F}(x,y)}$ is the set $\bar S:=S\cup\{\fc{x}+\fc{y}\}$, and also, in doing so, verify it is ordered under $\leq_+$ as in the diagram above. By \Cref{t:reducednormalform} every element of $I$ is a finite sum of elements of $S$; hence, as $S \subseteq \bar{S}$, it suffices to show $\bar{S}$ is closed under $+$.
Also recall that, via \eqref{eq:comlocalunits}$'$, $+$ is commutative when restricted to $I$, thus we need only check sums of pairs and not ordered pairs. 
Recall that $\leq_+$ is a partial order defined via $u\leq_+ v$ iff $u + v = v$.

As $0$ is neutral for $+$, $0+\bar{S}=\bar{S}$, and it is the least element in the order.
Set $\{a,b\}=\{x,y\}$, and fix $\bar{a}\in \{a,a'\}$ and $\bar b\in \{b,b'\}$. 
On the one hand, via \eqref{eq:coherence} and \eqref{eq:localunits}, we find
$$\fc{a}+\bar{a}\fc{b} = \tc{a}\bar{a}\fc{b} = \bar{a}\fc{b},$$
hence $\fc{a}\leq_{+} \tc{a}\bar{a}\fc{b}$.
Now, by \eqref{eq:orthodist} and \eqref{eq:coherence}, we see that
$$a\fc{b} + a'\fc{b} = \tc{a} \fc{b} =\fc{a}+\fc{b}, $$
hence $\bar{a}\fc{b}\leq_{+} \fc{a}+\fc{b}$.
Lastly, 
\begin{align*}
    \fc{a} + \bar{b}\fc{a} 
    &= \tc{a}\bar{b}\fc{a} && \eqref{eq:coherence}\\
    &= \tc{\fc{a}}\bar{b}\fc{a} && \text{($\tc{a} = \tc{\fc{a}}$ by \Cref{t:unitcoh})}\\
    &= \tc{\bar{b}}\fc{a}\bar{b} && \eqref{eq:Guz}\\
    &= \tc{\bar{b}}\fc{a} && \text{(\Cref{t:skeletal iden}(i))}\\
    &= \tc{{b}}\fc{a} &&  \text{($\tc{\bar{b}} = \tc{b}$ by \Cref{t:unitcoh})}\\
    &= \fc{b}+\fc{a}  && \eqref{eq:coherence}.
\end{align*}
Consequently, since $\fc{a}\leq_+ \bar{a}\fc{b}\leq_+ \fc{a}+\fc{b}$, it also follows that $\bar{a}\fc{b} + \bar{b}\fc{a} = \fc{a}+\fc{b} $. 
This completes all sums of pairs, and also verifies the order displayed in the diagram.
As $+$ is idempotent, it follows that $\bar{S}$ is closed under $+$ and thus $\bar{S}= I$. 
\end{proof}

\begin{corollary}\label{c:free2facts}
    Let $\m{F}:= \m{F}(x,y)$ be the free $2$-generated McCarthy algebra. Then the following hold:
    \begin{enumerate}
        \item $\Or{\m A}$ is a lattice for any $\m A \in \mathsf{HS}(\m{F})$.
        \item $\Or{\m{F}}$ is not distributive, and thus is not a Kleene lattice.
    \end{enumerate}
\end{corollary}
\begin{proof}
    For the first claim, note that since McCarthy algebras are generated by a single finite algebra ($\m{MK}$), each finitely generated free algebra in the variety must be finite. 
    Then $\m{F}$ must be finite, and so must be $\m A$.
    By \Cref{t:sufficent lattice} it suffices to show that the semilattice skeleton of $\m A$ has less than $16$ elements, and this follows from \Cref{t:F2skeleton}. 

    For the second claim, notice that the diagram from \Cref{t:F2skeleton} of the semilattice skeleton is nondistributive as a lattice. 
    Indeed, it contains a copy of $N_5$ via the sublattice formed by, e.g., $\{0,\fc{x},x\fc{y}, \fc{y}, \fc{x}+\fc{y}\}$.
    By \Cref{t:semilat skeleton}, this copy of $N_5$ is a sublattice of $\Or{\m{F}}$, and thus $\Or{\m{F}}$ is not a distributive lattice. 
\end{proof}

\section{Recovering McCarthy algebras from pseudo-Kleene posets}\label{tenerume}
In this section, we characterise the subclass of pseudo-Kleene posets which arise as images of McCarthy algebras via the mapping $\mathfrak{P}$.
In the following lemma and theorem we reveal the fundamental observations of this section. In particular, the lemma below shows that McCarthy products and sums can be written in terms of (necessarily) existing meets and joins from $\preceq$, with the last item highlighting the observation noted in \Cref{rem: def of prod}.
\begin{lemma}\label{anacardo}\label{sedano}
Let $\alga$ be a C-algebra and $\Or{\m A}$ its associated pseudo-Kleene poset. 
For every $a,b \in A$, the following hold: 
\begin{enumerate}
    \item\label{item: ab meet 0a<b} If $\fc{a} \preceq b$, then $ab=a \land b$.
    \item\label{item: a+b join b<1a} if $b \preceq \tc{a}$, then $a+b=a \lor b$.
    \item\label{item: ab as lat ops}  $ab = a \land (\Fa{a}\vee b)$ and $a + b  = a \vee (\Ta{a} \land b).$
\end{enumerate}
\end{lemma}

\begin{proof}
For \cref{item: ab meet 0a<b}, we first show $ab$ is a lower bound for $\{a,b\}$.
From \Cref{t: prec-compat}\eqref{item: 2 prec-compat} we have $ab \preceq a$. 
On the other hand, to verify $ab \preceq b$, we have that $ab\cdot b = ab$ always holds via the associativity and idempotency of product, while $b+ ab=b$ is verified below using the assumption $\fc{a} \preceq b$:
\begin{align*}
        b + ab 
        &= b + \fc{b} + ab &&\eqref{eq:localunits}^\dual\\
        &= b + \tc{b}ab &&\eqref{eq:coherence}\\
        &=  b + \tc{a}ba &&\eqref{eq:A3}\\
        &= b + \fc{a} + ba &&\eqref{eq:coherence}\\
        &= b + ba &&\text{($b+ \fc{a}=b$, since $\fc{a} \preceq b$)}\\
        &=b &&\eqref{eq:leftabs}.
\end{align*}
So $ab$ is a lower bound for $\{a,b\}$. 
That $ab$ is the greatest lower bound is immediate from \Cref{t: prec-compat}\eqref{item: 3 prec-compat}.
Since $\tc{a'}=\tc{a}$, \cref{item: a+b join b<1a} is simply the De~Morgan dual of \cref{item: ab meet 0a<b}.


For \cref{item: ab as lat ops}, note that by items (1)-(2) and Lemma \ref{t: commutes to lattice}(2),  $b\vee \Fa{a} = b+\Fa{a} = b + \fc{a}$. 
Since $\Fa{a}=\fc{a} \preceq b \vee \fc{a}$, we have that 
\begin{align*}
    a \land (b\vee \Fa{a}) 
        &= a(b + \fc{a}) &&\eqref{item: ab meet 0a<b}~\&~\eqref{item: a+b join b<1a}\\
        & = a(a' + b + \fc{a}) &&\eqref{eq:divis}\\
        &= a(a' + b + a' +\fc{a'}) &&\eqref{eq:leftreg}^\dual~\&~\text{Prop.~\ref{t:unitcoh}}\\
        &= a(a' +b) &&\eqref{eq:leftabs}^\dual~\&~\eqref{eq:leftreg}^\dual\\
        &=ab &&\eqref{eq:divis}.
\end{align*}
The second claim follows by the De~Morgan laws.
\end{proof}



In the lemma below, we present the aforementioned necessary conditions.

\begin{theorem}\label{t:O(A)}
    For any C-algebra $\m A$, the pseudo-Kleene poset $\Or{\m A}$ satisfies the following for each $x,y\in A$:
    \begin{enumerate}
        \item\label{item:O(A)1} $\Fa{x}\preceq y$ implies $x\land y$ exists in $\Or{\m A}$.
        \item\label{item:O(A)2} $\Fa{x}\preceq y$ implies $\Ta{x}\land y = (x\land y) \vee (x' \land y)$.
    \end{enumerate}
\end{theorem}
\begin{proof}
 Recall that $\Or{\m A}$ is a pseudo-Kleene poset by \Cref{t: Mc is PK}.  
 That it satisfies \cref{item:O(A)1} is immediate from \Cref{anacardo}\eqref{item: ab meet 0a<b} and \Cref{t: commutes to lattice}(2). For \cref{item:O(A)2}, first note that for any $x,y\in A$, by setting $a = xy$ and $b=x'y$, using \eqref{eq:orthodist} and \Cref{t:unitcoh} we find  
$$a+b = xy + x'y=\tc{x}y = \tc{x'}y = x'y+xy = b+a,$$
and since $a+b=b+a$ implies $a + b = a\vee b$ from \Cref{t: commutes to lattice}\eqref{item: ab=ba is meet}, it follows that $\tc{x}y = xy \vee x'y$. 
Note that $\Ta{x}y = xy \vee x'y$ since $\Ta{x}=\tc{x}$. 

Now, upon the assumption $\Fa{x}\preceq y$, from \Cref{anacardo}(1) it follows that $xy = x\land y$ and $x'y = x'\land y$.
Moreover, by \Cref{anacardo}(3) and the fact that $\Fa{\Ta{x}} = \Fa{x}$, we see that $\Ta{x}y := \Ta{x}\land (\Fa{\Ta{x}}\vee y) = \Ta{x}\land (\Fa{x}\vee y)=\Ta{x}\land y$.
So $\Fa{x}\preceq y$ implies 
\begin{equation*}
   \Ta{x}\land y= \Ta{x}y= xy \vee x'y = (x\land y) \vee (x'\land y). \qedhere 
\end{equation*}
\end{proof}

\subsection{{\ppk}s and the psp-condition}
In this section we show how McCarthy algebras arise from certain pseudo-Kleene posets, guided by \Cref{t:O(A)}. 
\begin{definition}
    A pseudo-Kleene poset $\mathcal{P}$ is called \emph{locally lattice-ordered} -- for short, a \emph{LLPK poset} -- if it satisfies the following for each $x,y\in P$:
     \begin{equation}
     \tag{llo}
     \label{eq:proj}
        \Fa{x} \leq y \implies x\land y \text{ exists in }\poset{P},
    \end{equation}
    or, equivalently, $x\vee y$ exists in $\poset{P}$ whenever $x\leq \Ta{y}$.
\end{definition}

Like \eqref{eq:orthog}, \eqref{eq:proj} is trivially satisfied whenever $\leq$ is a lattice order, and therefore the classes of pseudo-Kleene lattices and LLPK lattices coincide.

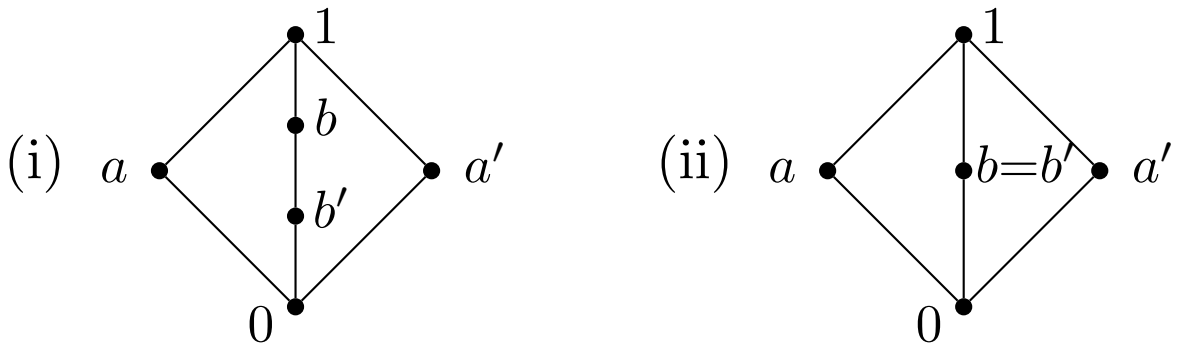
\begin{figure}
    \centering
(i)
\begin{tikzpicture}[>=latex,line join=bevel,scale = .6, font = \small, every node/.style={circle, draw, fill=black}, inner sep = 1pt, baseline={(current bounding box.center)}]
\node[label = {[below left]  $0~$}] (bot) at (0,0) {};
\node[label = {[right]  $b'$}] (b') at (0,1)  {};
\node[label = {[right]  $b$}] (b) at (0,2) {};
\node[label = {[right] $1$}] (top) at (0,3) {};
\node[label = {[left] $a\phantom{{}'}$}] (a) at (-1.5,1.5){};
\node[label = {[right] $~a'$}] (a') at (1.5,1.5){};
\draw (bot) -- (a) -- (top) -- (a') -- (bot);
\draw (bot) -- (b') -- (b) -- (top);
\end{tikzpicture}
\qquad
(ii)
\begin{tikzpicture}[>=latex,line join=bevel,scale = .6, font = \small, every node/.style={circle, draw, fill=black}, inner sep = 1pt, baseline={(current bounding box.center)}]
\node[label = {[below left]  $0~$}] (bot) at (0,0) {};
\node[label = {[right]  $b{=} b'$}] (b') at (0,1.5)  {};
\node[label = {[right] $1$}] (top) at (0,3) {};
\node[label = {[left] $a\phantom{{}'}$}] (a) at (-1.5,1.5){};
\node[label = {[right] $~a'$}] (a') at (1.5,1.5){};
\draw (bot) -- (a) -- (top) -- (a') -- (bot);
\draw (bot) -- (b') -- (top);
\end{tikzpicture}
    \caption{Two super-paraorthomodular pseudo-Kleene lattices that fail the \ref{eq:pspc}.} 
    \label{fig:spUOP not psp}
\end{figure}

Let $\poset{P}$ be a {\ppk}, and suppose $\Fa{a}\leq b$ for some $a,b\in P$.
By \eqref{eq:proj}, $a\land b$ and, since $\Fa{a'} = \Fa{a}$, $a'\land b$ exist in $\poset{P}$.
Moreover, since $a'\land b\leq a' \leq (a\land b)' \leq \Ta{a\land b}$, \eqref{eq:proj} implies $(a\land b) \vee (a'\land b)$ exists in $\poset{P}$. 
Clearly, it holds that $(a\land b) \vee (a'\land b) \leq \Ta{a}\land b$.
However, these elements need not coincide in {\ppk}s. In both posets in \Cref{fig:spUOP not psp}, for example, we see that $\Fa{a}=0 \leq b$ but $(a\land b) \vee (a'\land b) = 0 \neq b = \Ta{a} \land b$. 
Moreover, the operation $\km$ need not be associative in a {\ppk}. 
Indeed, using \Cref{fig:spUOP not psp}(i) we see that 
$b\km a := b \land (\Fa{b}\vee a)= b\land (b' \vee a) = b\land 1 = b$, $b\km 0 = b \land (b' \vee 0)= b\land b' = b'$, and $a\km b := a \land (\Fa{a}\vee b)= a \land (0 \vee b)= a\land b = 0$, thus associativity fails as $(b\km a)\km b = b\km b = b\neq b' = b\km  0 = b\km( a\km b)$.

In this way, we say that a {\ppk} satisfies the \emph{projective-sp condition} if the following holds:
\begin{equation}\tag{psp-condition}\label{eq:pspc}
    \Fa{x}\leq y \implies \Ta{x}\land y = (x\land y) \vee (x' \land y)
\end{equation}
    or, equivalently, $\Fa{x}\vee y = (x\vee y)\land (x'\vee y)$ whenever $y\leq \Ta{x}$.

The following is immediate from \Cref{t:O(A)}.
\begin{theorem}\label{t: pK-Mc}
    For any McCarthy algebra $\m A$, 
    $\Or{\m A}$ is a bounded LLPK poset with the psp-condition.
\end{theorem}





It is easy to see that any LLPK poset also satisfies \eqref{eq:orthog}. 
Indeed, if $a\leq b'$, then $a\leq \Ta{b'}=\Ta{b}$, from which \eqref{eq:proj} entails $a\vee b$ must exist. 
Consequently, bounded {\ppk}s form a subclass of UOPs.
Similarly, any {\ppk} with the \ref{eq:pspc} also satisfies \eqref{eq:sp-cond}. 
Indeed, assuming $a\leq b$, then $\Fa{a}\leq b$, from which \eqref{eq:pspc} entails $\Ta{a}\land b = (a\land b) \vee (a'\land b)$, and so $a \vee (a' \land b) \leq (a \lor a') \land b = (a \land b) \lor (a' \land b) \leq a \vee (a' \land b)$.
We collect these observations in the proposition below.

\begin{proposition}\label{t:psp->sp}
    The class of bounded {\ppk}s forms a subclass of UOPs. Moreover, the class of bounded {\ppk}s satisfying the \ref{eq:pspc} forms a subclass of UOPs satisfying the \ref{eq:sp-cond}.
\end{proposition}

Every {\ppk} $\poset{P}$ admits (De~Morgan-dual) idempotent operations $\km$ and $\kp$ over $P$. 

\begin{proposition}\label{t: ppK prop1}
    For any {\ppk} $\poset{P}$, the following hold:
    \begin{enumerate}
        \item\label{item: ppk1} For each $x,y\in P$, the elements $\Fa{x}\vee y$ and $x\land(\Fa{x}\vee y)$ exist in $\poset{P}$; dually, $\Ta{x}\land y$ and $x\vee (\Ta{x}\land y)$ exist in $\poset{P}$. 
        \item The set $P$ admits binary operations $\km$ and $\kp$ defined via:
    $$
        x\km y := x\land (\Fa{x}\vee y) 
        \qquad\text{and}\qquad
        x\kp y := x\vee (\Ta{x} \land y ).
    $$
    Moreover, these operations are idempotent and De~Morgan dual.
    \end{enumerate}
\end{proposition}
\begin{proof}
\Cref{item: ppk1} is a consequence of \eqref{eq:proj} in the presence of \eqref{eq:kr}. 
Indeed, for $a,b\in P$, since $\Fa{a}\leq \Ta{b}$, instantiating $x \mapsto \Fa{a}$ and $y\mapsto b$, we have $x\leq \Ta{y}$ and so $x\vee y=\Fa{a}\vee b$ exists in $\poset{P}$ by the \ref{eq:proj}-condition for $\vee$. 
Consequently, by instantiating $x\mapsto a$ and $y\mapsto \Fa{a}\vee b$, we have $\Fa{x}\leq y$ and thus $x\land y = a \land (\Fa{a}\vee b)$ exists in $\poset{P}$ by the \eqref{eq:proj} condition for $\land$. 
Since $\poset{P}$ is an involutive poset, the remaining claims are simply the De~Morgan duals of those just established.

It is therefore immediate from \eqref{item: ppk1} that $\km$ and $\kp$ are well-defined for each pair of elements $x,y\in P$, and therefore define total operations over $P$.
Clearly these operations are De~Morgan dual via the involution $'$. 
Idempotency follows since $\Fa{x}\leq x$ and $x\leq \Ta{x}$ hold.
\end{proof}

As it will be useful for what follows, let us dispense with some basic properties that hold for these operations in {\ppk}s.
Hereafter, we will omit the superscripts from $\km$ and $\kp$ when there is no danger of confusion.

\begin{proposition}\label{t: ppK prop}
    Let $\poset{P}$ be a \ppk. 
    The following hold for each $x,y,z \in P$:
    \begin{enumerate}
        \item\label{a:basic} $\Fa{x} \leq y \implies x \cdot y = x \land y $; consequently $x \cdot \Ta{y} = x \land \Ta{y}.$
        \item\label{b:basic} $y \leq \Ta{x} \implies x + y = x \vee y $; consequently $x + \Fa{y} = x \vee \Fa{y}.$
        \item\label{c:basic} $\Fa{x} \leq x y \leq x \leq x+ z \leq \Ta{x}$.
        \item\label{d:basic} $x y \leq \Ta{x} \land \Ta{y}$ and $\Fa{x}\vee \Fa{y} \leq x + y$.
        \item\label{e:basic} $\Fa{x} \leq \Fa{x * y}$ and $\Ta{x * y} \leq \Ta{x}$ for ${*}\in\{{\km},{\kp}\}$.

    \item\label{item: order from ops} For each $x,y\in P$, $x\leq y$ iff $xy = x$ and $y+ x = y$.
    \end{enumerate}
\end{proposition}
\begin{proof}
The first claims for items \ref{a:basic} and \ref{b:basic} are immediate from the definition of $\cdot$ and $+$ in \Cref{t: ppK prop1}, and therefore the second claims follow from \ref{eq:kr}. 
Similarly, item~\ref{c:basic} is immediate by definition of the operations.

For item~\ref{d:basic}, first note that the elements $\Ta{x}\land \Ta{y}$ and $\Fa{x}\vee \Fa{y}$ exist follow from items~\ref{a:basic} and \ref{b:basic}.  
The first claim is immediate from item~\ref{c:basic} and \ref{eq:kr} as $xy\leq \Ta{x}$ and $xy\leq \Fa{x}\vee y \leq \Ta{y}$; similarly, $ \Fa{x}\leq  x + y$ and $\Fa{y} \leq \Ta{x} \land y \leq x + y$.

Item~\ref{e:basic} follows from \eqref{c:basic} since, for $*\in \{ \cdot,+\}$, $\Fa{x}\leq x* y $ and $\Fa{x}=\Fa{x'}\leq (x* y)'$; similarly, $x * y \leq \Ta{x}$ and $(x* y)' \leq \Ta{x'}=\Ta{x}$.

Finally, for \cref{item: order from ops}, let $a,b\in P$. If $a\leq b$ then, on the one hand, also $\Fa{a}\leq b$ hence $ab := a \land(\Fa{a}\vee b) = a\land b = a$, while on the other hand, also $a \leq \Ta{b}$ thus $b+a:= b \vee (\Ta{b}\land a)=b\vee a = b$. 
This establishes the forward implication. 
For the converse, suppose $ab = a$ and $b+a = b$. Observe
\begin{align*}
  a 
    &\leq \Fa{a} \vee b   && (a=ab)\\
    &= (\Ta{b} \land \Fa{a})\vee b && \eqref{eq:kr}\\
    &\leq (\Ta{b} \land a) \vee b && (\Fa{a}\leq a)\\
    & = b+a&&\text{Def.~of $\kp$}\\
    & = b &&(b+a = b).
\end{align*} 
Thus completing our claim.
\end{proof}

\subsection{The \ref{eq:pspc} and McCarthy algebras}

Now, \Cref{t: ppK prop1} leads us to the following definition.

\begin{definition}\label{d: llpk alg}
    %
    We denote  by $\Var{\ppkA}$ the class of all algebras of the form $\Ar{\poset{P}}:=\str{P,\cdot,+,\nc{}}$ where $\poset{P}$ is an {\ppk}. When $\poset{P}$ is bounded, we implicitly assume the constants $0$ and $1$ (which are, a fortiori, two-sided units for $+$ and $\cdot$, respectively) to be included in the signature of $\Ar{\poset{P}}$. The corresponding class is denoted by $\Var{u}\Var{\ppkA}$. 
\end{definition}

We note that multiplication and addition are idempotent, but not generally associative, in $(\Var{u})\Var{\ppkA}$ (see \Cref{fig:spUOP not psp}). The class is thus one of idempotent (unital) groupoids with involution, or \emph{i-(u)bandoids} for short.
As we will see in the next section, it is not difficult to verify that $(\Var{u})\Var{\ppkA}$ forms a quasi-variety of i-(u)bandoids. 
But first, we investigate the relationship between {\ppkA}s and McCarthy algebras.


\begin{lemma}\label{t: Mc poset equiv}
    Let $\poset{P}$ be a \ppk. 
    Then the algebra $\Ar{\poset{P}}$ satisfies the identities \eqref{eq:leftabs} and \eqref{eq:comlocalunits}.
    Consequently,
    $\Ar{\poset{P}}$ is a McCarthy algebra whenever $\poset{P}$ is bounded and the operations $\cdot$ and $+$ are associative and satisfy \ref{eq:divis} and \ref{eq:orthodist}. 
\end{lemma}
\begin{proof}
    Fix $a,b\in P$. We have seen that $a(a+b):= a \land (\Fa{a}\vee (a + b))= a\land (a+b) = a $ by \Cref{t: ppK prop}, hence \eqref{eq:leftabs} holds. 
    That \eqref{eq:comlocalunits} holds is immediate from \ref{eq:kr} and \Cref{t: ppK prop}. 
    The final claim therefore follows from the axiomatisation of McCarthy algebras presented in \Cref{t:equivAxioms}.
\end{proof}

We will show that an algebra $\Ar{\poset{P}}$ is a McCarthy algebra whenever $\poset{P}$ is a bounded {\ppk} with the \ref{eq:pspc}. 
Towards this, we provide the following technical lemmas.
As we will see, the main technicality in establishing this fact is verifying that the operation $\cdot$ is associative.

\begin{lemma}\label{t: pspc lem}
    Let $\poset{P}$ be an {\ppk}.
    \begin{enumerate}
        \item\label{item: psp equiv} $\poset{P}$ satisfies the \ref{eq:pspc} iff the following holds for each $x,y\in P$:
    \begin{equation*}
        \Ta{x}\cdot y = xy \vee x' y, 
    \end{equation*}
    or, equivalently, $\Fa{x}+ y = (x+ y)\land (x' + y)$.

    \item If $\poset{P}$ satisfies the \ref{eq:pspc}, then  $\Ta{x}\land (y \vee \Fa{x}) = (\Ta{x}\land y) \vee \Fa{x}$ holds for each $x,y\in P$. Consequently, $P$ satisfies:
\begin{equation}\label{eq:kcoh}\tag{psp-coherence}
        xy \vee x'y =\Ta{x}\cdot y = \Fa{x} + y = (x+y)\land (x'+y).
    \end{equation}
    \end{enumerate}
\end{lemma}

\begin{proof}
For item~\ref{item: psp equiv}, first suppose $\poset{P}$ satisfies the \ref{eq:pspc}. Then for $a,b\in P$, recall that $\Fa{a}\vee b$ exists by \Cref{t: ppK prop1}\eqref{item: ppk1}. Since $\Fa{a}\leq \Fa{a}\vee b$, by \eqref{eq:pspc} we have 
$$\Ta{a}\cdot b :=\Ta{a}\land (\Fa{a}\vee b) = (a \land (\Fa{a}\vee b)) \vee (a' \land (\Fa{a}\vee b)) = ab \vee a'b. $$
On the other hand, suppose $\poset{P}$ satisfies $\Ta{x} y = xy \vee x'y$. Then, from the assumption that $\Fa{x}\leq y$, from Proposition \ref{t: ppK prop} we have $u \cdot y = u \land y$ for each $u\in \{x,x',\Ta{x} \}$.
Thus $\Ta{x}\land y = (x\land y)\vee (x'\land y)$.

For item 2, it suffices to verify $\Ta{x}\cdot y = \Fa{x} + y$ holds in the presence of the \ref{eq:pspc}. Towards this, 
we first prove that $(\star):y'\km \Fa{x} = y' \land \Ta{x}y $. Indeed,
\begin{align*}
    y'\cdot \Fa{x} &= y' \land (\Fa{x}\vee \Fa{y}) &&\text{Def.~of $\km$}\\
    &= y' \land (\Fa{x}\vee \Fa{y}) \land \Ta{x} &&\text{\eqref{eq:kr} \& Prop.~\ref{t: ppK prop1}\eqref{item: ppk1}}\\
    &= y' \land (y' \vee\Fa{x}) \land (y\vee\Fa{x}) \land \Ta{x} &&\text{\ref{eq:pspc} via \ref{eq:kr}}\\
    &= y'  \land (\Fa{x}\vee y) \land \Ta{x} &&\text{absorption}\\
    &= y' \land \Ta{x}y &&\text{Def.~of $\km$ since $\Fa{x}=\Fa{\Ta{x}}$.}
\end{align*}
Finally, observe
\begin{align*}
    \Ta{x} y 
        & = \Fa{x} \vee \Ta{x}y && \text{Prop.~\ref{t: ppK prop}\eqref{c:basic}}\\
        & = \Fa{x} \vee (\Ta{y} \land \Ta{x}y) &&\text{Prop.~\ref{t: ppK prop}\eqref{d:basic}}\\
         & = \Fa{x} \vee (y \land \Ta{x}y) \vee (y' \land \Ta{x}y) && \text{\ref{eq:pspc} via Prop.~\ref{t: ppK prop}(3)}\\
        & = \Fa{x} \vee (y\land \Ta{x}) \vee y'\Fa{x} &&(\star)\\
        & = \Fa{x} \vee (y\land \Ta{x})\vee \Fa{y} \vee y'\Fa{x} &&\text{Prop.~\ref{t: ppK prop}\eqref{c:basic}}\\
        & = (\Fa{x} + y) \vee (\Fa{x}\vee \Fa{y}) \vee y'\Fa{x} &&\text{Def.~of $\cdot$ since $\Ta{x}=\Ta{\Fa{x}}$} \\
        & = (\Fa{x} + y) \vee (\Fa{x}\vee \Fa{y}) &&\text{Def.~of $+$} \\
        & = \Fa{x} + y && \text{Prop.~\ref{t: ppK prop}\eqref{d:basic}} \hfill \qedhere.
\end{align*}
\end{proof}

\begin{remark}
    We note that the equation $\Ta{x} \cdot y = \Fa{x}+ y$ is not equivalent to the \ref{eq:pspc} for {\ppk}s, as it holds for the poset in \Cref{fig:spUOP not psp}(ii).
    Indeed, on the one hand, if $x = b$ then $\Ta{x}\cdot y = b = \Fa{x}+ y$ by absorption since $\Ta{b}=b=\Fa{b}$ as $b=b'$. On the other hand, if $x\in \{a,a',0,1\}$ then $\Ta{x} = 1$ and $\Fa{x}=0$, so $\Ta{x} \cdot y = 1\cdot y = y = 0+y = \Fa{x}+y$.
\end{remark}

Henceforth, we will use concatenation in place of $\km$, with the convention that it binds tighter than all other (partial) operation symbols.
\begin{lemma}\label{t: psp lem}
    Let $\poset{P}$ be a {\ppk} with the \ref{eq:pspc}. 
    Then the following hold for each $x,y,z\in P$:
    \begin{enumerate}
        \item\label{item: *pi} $x\cdot y = x \land \Ta xy$ and $x+ y = x\vee \Ta xy$
        \item\label{item: divis} $x\mc y = x \land (x' + y)$
        \item\label{item: Fxy} $x\mc \Fa{y} = \Fa{x\mc y}$ and $x+ \Ta{y} = \Ta{x+y}$
        \item\label{item: absass} $x\mc y = x \land (x + z)y$
        \item\label{item: pi ass} 
        $\Ta{x}{}\cdot yz =  \Ta xy \cdot z$
    \end{enumerate}
\end{lemma}

\begin{proof}
    Fix $a,b,c\in P$.
    For \cref{item: *pi}, we have $ab := a \land (\Fa{a}\vee b) = a \land \Ta{a} \land (\Fa{a}\vee b) = a \land \Ta{a}{b}$. 
    On the other hand, we find $a+b:=a\vee(\Ta{a}\land b) = a\vee \Fa{a}\vee (\Ta{a}\land b) = a \vee (\Fa{a}+b)$ which, by (\ref{eq:kcoh}), coincides with $a\vee \Ta ab$.
    
    For \cref{item: divis}, we find
    \begin{align*}
    a\cdot b 
        &= a \land \Ta{a}{b}&& \eqref{item: *pi}\\
        &= a\land (a + b) \land (a' +b) && \eqref{eq:kcoh} \\
        &= a\land (a' +b) &&\text{Prop.~\ref{t: ppK prop}\eqref{c:basic}}.
    \end{align*}
    For \cref{item: Fxy}, observe
    \begin{align*}
        \Fa{ab} 
            &= ab \land (ab)' &&\text{Def.~of $\Fa{ab}$}\\
            &= ab \land (a' + b') &&\text{De Morgan}\\
            &= ab \land a\land (a' + b' ) && \text{Prop.~\ref{t: ppK prop}\eqref{c:basic}}\\
            &= ab \land ab' &&\text{\eqref{item: divis}}\\
            &= a \land (\Fa{a} \vee b) \land (\Fa{a} \vee b') &&\text{Def.~of $\km$}\\
            & =a \land (\Fa{b} \vee \Fa{a} ) &&\text{(psp-condition)}\\
            &=a \mc \Fa{b} &&\text{Def.~of $\km$}.
    \end{align*}

    In anticipation for the arguments for remaining items, we first verify that the following claims hold:
    \begin{enumerate}[(i)]
         \item\label{item: Fx v Fy} $\Fa{\Ta{x}{y}} = \Fa{x}\vee \Fa{y}$ and $\Ta{\Ta{x}{y}} = \Ta{x}\land \Ta{y}$.
         \item\label{subit:*} $(x+z)y = (x+z)\cdot\Ta{x}{y}$.
         \item\label{item: pi comp} 
         $\Ta{x}\cdot \Ta{y}z = \Ta{\Ta{x}y}\cdot z$.
    \end{enumerate}
    
    Claim \eqref{item: Fx v Fy} follows from \eqref{item: Fxy} and \eqref{eq:kcoh}: 
    $\Fa{a}\vee \Fa{b} = \Fa{a} + \Fa{b} =\Ta{a}\cdot \Fa{b} = \Fa{\Ta{a}\cdot b}  $.
    For claim~\eqref{subit:*}, we find:
    \begin{align*}
        \Ta{a+c}\cdot{\Ta{a}{b}} 
            &= \Fa{a+c} + \Ta{a}b &&\eqref{eq:kcoh}\\
            &= \Fa{a+c}\vee (\Ta{a+c} \land \Ta{a}{b}) &&\text{Def.~of $\kp$}\\
            &= \Fa{a+c}\vee (\Ta{a+c} \land \Ta{a}\land (\Fa{a}\vee b)) &&\text{Def.~of $\km$}\\
            &= \Fa{a+c}\vee (\Ta{a+c} \land (\Fa{a}\vee b)) &&\text{Prop.~\ref{t: ppK prop}\eqref{e:basic}}\\
            &= \Ta{a+c}\land (\Fa{a+c} \vee (\Fa{a}\vee b)) &&\eqref{eq:kcoh}\\
            &= \Ta{a+c}\land (\Fa{a+c} \vee  b) &&\text{Prop.~\ref{t: ppK prop}\eqref{e:basic}}\\
            &=\Ta{a+c}{b}&&\text{Def.~of $\km$}.
    \end{align*} 
    Thus by (i) $(a+c)b = (a+c)\land \Ta{a+c}{b} = (a+c)\land \Ta{a+c}\cdot{\Ta{a}{b}}  = (a+c)\cdot\Ta{a}{b}$.

    For claim \eqref{item: pi comp}, observe:
    \begin{align*}
        \Ta{a}\cdot \Ta{b}c
            &= \Ta{a} \land (\Fa{a} \vee \Ta{b}{c}) &&\text{Def.~of $\km$}\\
            &= \Ta{a} \land \Ta{b}\land (\Fa{a} \vee \Ta{b}{c}) &&\eqref{eq:kr} , \text{(Prop. \ref{t: ppK prop}(3))}\\
            &= \Ta{a} \land \Ta{b}\land  (\Fa{a} \vee \Fa{b} \vee(\Ta{b}\land c)) &&\eqref{eq:kcoh}\\
            &= \Ta{\Ta{a}\cdot{b}}\land  (\Fa{\Ta{a}\cdot{b}} \vee(\Ta{b}\land c)) &&\text{Claim \eqref{item: Fx v Fy}}\\
            &= \Fa{\Ta{a}\cdot{b}}\vee  (\Ta{\Ta{a}\cdot{b}} \land (\Ta{b}\land c)) &&\eqref{eq:kcoh}\\
            &= \Fa{\Ta{a}\cdot{b}}\vee  (\Ta{\Ta{a}\cdot{b}} \land c) &&\text{Claim \eqref{item: Fx v Fy}}\\
            &= \Fa{\Ta{a}\cdot{b}}+c&&\text{Def.~of $\kp$}\\
            &= \Ta{\Ta{a}\cdot{b}}\cdot c&& \eqref{eq:kcoh}.
    \end{align*}
    
    We now verify \cref{item: absass} below. Along the way we use the fact $(\star): a'\Fa{c} = \Fa{a+c}$, which follows from item~\ref{item: Fxy} as $\Fa{c}=\Fa{c'}$ and $\Fa{a'c'} = \Fa{a+c}$.
    \begin{align*}
        a\cdot b 
            &= a \land (a' +b) &&\eqref{item: divis} \\
            &= a \land (a' \vee \Ta{a}{b})&& \eqref{item: *pi} \\
            &= a \land ((a' \vee a'\Fa{c}) \vee \Ta{a}{b}) &&\text{Prop.~\ref{t: ppK prop}\eqref{c:basic}}\\
            &= a \land (a' \vee \Fa{a+c} \vee \Ta{a}{b}) &&\text{$(\star)$}\\
            &= a \land (a' + (\Fa{a+c} \vee \Ta{a}{b})) && \text{\ref{eq:kr}, Prop.~\ref{t: ppK prop}\eqref{c:basic}}
            \\
            &= a \cdot (\Fa{a+c} \vee \Ta{a}{b}) &&\eqref{item: divis}\\
            &= a \land (\Fa{a+c} \vee \Ta{a}{b}) &&\text{Prop. \ref{t: ppK prop}(1,5)}\\
            &= a \land (a + c) \land (\Fa{a+c} \vee \Ta{a}{b}) &&\text{Prop.~\ref{t: ppK prop}\eqref{c:basic}}\\
            &= a \land (a + c)\cdot\Ta{a}{b} && \text{Def.~of $\km$}\\
            &= a \land (a + c)b && \text{Claim \eqref{subit:*}}.
    \end{align*}
The fifth inequality is justified as follows. By Proposition \ref{t: ppK prop}.(5), we have $\Fa{a+c} \vee \Ta{a}{b} \leq \Ta{a}=\Ta{a'}$. Hence $a' + (\Fa{a+c} \vee \Ta{a}{b}) = a' \vee (\Fa{a+c} \vee \Ta{a}{b})$.
    
    Towards establishing \cref{item: pi ass}, first we show that $\Ta{a}\cdot{bc} \leq \Ta{a}{b}\cdot c$. 
    Indeed, $\Ta{a}\cdot{bc} \leq \Ta{a}\cdot{b}$ since $bc\leq b$, and
      $$  \Ta{a}\cdot {bc}   \leq  \Fa{a} \vee bc \leq \Fa{a} \vee (\Fa{b} \vee c) = (\Fa{a}\vee \Fa{b}) \vee c = \Fa{\Ta{a}{b}} \vee c,  $$
    hence $\Ta{a}\cdot{bc} \leq \Ta{a}{b} \land (\Fa{\Ta{a}{b}} \vee c) = \Ta{a}{b}\cdot c $.
    We verify the reverse inequality below:
    \begin{align*}
        \Ta{a}{b}\cdot c 
            &=  \Ta{a}{b} \land \Ta{\Ta{a}{b}}{c} &&\eqref{item: *pi}\\
            &=  \Ta{a}{b} \land \Ta{a}(\Ta{b}{c}) &&\text{Claim \eqref{item: pi comp}}\\
            &=  \Ta{a}{b} \land \Ta{a}(b'c \vee bc) &&\text{Lemma \ref{t: pspc lem}(1)}\\
            &\leq  \Ta{a}{b} \land \Ta{a}(b' \vee bc) &&\text{Prop.~\ref{t: ppK prop}\eqref{c:basic}}\\
            &=  \Ta{a}(b \vee bc) \land \Ta{a}(b' \vee bc) &&\text{Prop.~\ref{t: ppK prop}\eqref{c:basic}}\\
            &=  \Ta{a} \land (b \vee bc \vee \Fa{a}) \land (b' \vee bc \vee \Fa{a})
             &&\text{Def.~of $\km$}\\
             &=  \Ta{a} \land (\Fa{b} \vee (bc  \vee \Fa{a})) 
             &&\eqref{eq:pspc}\\
             &= \Ta{a} \land(bc  \vee \Fa{a})&&\text{Prop.~\ref{t: ppK prop}\eqref{c:basic}} \\
             &= \Ta{a}\cdot{bc}&&\text{Def.~of $\km$}.
    \end{align*}
    Therefore $\Ta{a}{b}\cdot c=\Ta{a}\cdot {bc}$.
\end{proof}

\begin{theorem}\label{t: llpk is mc}
    $\Ar{\poset{P}}$ is a McCarthy algebra for any bounded {\ppk} $\poset{P}$ satisfying the \ref{eq:pspc}.
\end{theorem}
\begin{proof}
By \Cref{t: Mc poset equiv}, we need only verify that associativity, \ref{eq:divis}, and \ref{eq:orthodist} hold in $\Ar{\poset{P}}$. 
    For associativity, observe
    \begin{align*}
        ab \cdot c 
            &=ab \land (ab + a'b)c && \text{\Cref{t: psp lem}\eqref{item: absass}}\\
            &= ab \land (\Ta{a}{b})c &&\text{\eqref{eq:kcoh}, Prop. \ref{t: ppK prop}(2)}\\
            &= a \land \Ta{a}{b} \land (\Ta{a}{b})c &&\text{\Cref{t: psp lem}\eqref{item: *pi}}\\
            & = a  \land (\Ta{a}{b})c &&\text{\Cref{t: ppK prop}\eqref{c:basic}}\\
            & = a \land \Ta{a}(bc) &&\text{\Cref{t: psp lem}\eqref{item: pi ass}}\\
            & = a \cdot bc &&\text{\Cref{t: psp lem}\eqref{item: *pi}}.
    \end{align*}

    For \ref{eq:divis}, we see that 
    \begin{align*}
        xy 
            &= x \land(x'+ y) &&\text{\Cref{t: psp lem}\eqref{item: divis}}\\
            &= x\land \Ta{x}(x'+ y)  &&\text{\Cref{t: ppK prop}\eqref{c:basic}}\\
            &= x\cdot (x'+y) &&\text{\Cref{t: psp lem}\eqref{item: *pi}}.
    \end{align*}

    For \ref{eq:orthodist}, we find
    \begin{align*}
        xy + x'y 
        &= xy \vee (\Ta{xy} \land x'y) &&\text{Def. of $\kp$}\\
        &= xy \vee ((x' + \Ta{y}) \land x'y) &&\text{\Cref{t: psp lem}\eqref{item: Fxy}}\\
        &= xy \vee x'y &&\text{\Cref{t: ppK prop}\eqref{c:basic}}\\
        & = \Ta{x} \mc y &&\eqref{eq:kcoh}.
    \end{align*}
    The claim follows since $\tc{x}:=x+ x' = \Ta{x}$ as $x'\leq \Ta{x}$.
    Therefore $\Ar{\poset{P}}$ is a McCarthy algebra.
\end{proof}

\begin{remark}\label{rem: C-alg ax}
Unsurprisingly, the analogous result also holds in the unbounded (constant-free) case, i.e., that $\Ar{\poset{P}}$ is a C-algebra whenever $\poset{P}$ is a {\ppk} satisfying the \ref{eq:pspc}. 
While technically challenging, the reader may verify that $\Ar{\poset{P}}$ satisfies the identities in \Cref{t:GuzAx}.
On the other hand, the (derivation in) the theorem verifies this as well since C-algebras are analogously axiomatised as in \Cref{t:equivAxioms}; i.e., an i-band is a C-algebra iff it satisfies the identities for \eqref{eq:leftabs}, \eqref{eq:divis}, \eqref{eq:orthodist}, and \eqref{eq:comlocalunits}. 
While this result is not stated in \cite{BSt2025}, nor explicitly proved, as that article concerned itself with the unital case, it can be verified throughout the derivations therein by judicious use of the \emph{(locally complemented)} identity mentioned in \Cref{t:unitcoh} to remove subterms containing the constant $0$/$1$; or alternatively, it is quickly verified in \emph{\texttt{Prover9}} (see \cite{StJgit}) that the aforementioned identities entail each of those from \Cref{t:GuzAx}.
\end{remark}

\section{A categorical perspective}\label{spinacio}

\subsection{Some preliminary correspondences}

Let us now return to the class $(\Var{u})\Var{\ppkA}$ of (unital) {\ppkA}-algebras. 
First, we aim to verify that $(\Var{u})\Var{\ppkA}$ indeed forms a quasi-variety of i-(u)bandoids.
Note that the definition of $\preceq$ and $\Or{\_}$ from \Cref{cicoria} is applicable to i-(u)bandoids, where we recall $a\preceq b$ iff $a\cdot b = a$ and $b + a = b$. 

In what follows, let $r,s,t$ be i-(u)bandoid terms, $E$ a set of equations, and $x,y,z$ variables not occurring in $r,s,t$, nor $E$.
We use $s\preceq t$ as shorthand for the conjunction $st = s ~\&~t+s = t$ of equations in the antecedent of a quasi-identity, 
while $s\preceq t$ appearing in the consequent of a quasi-identity $E\Rightarrow s\preceq t$ is used as shorthand for the set of two quasi-identities $E\Rightarrow s t = s$ and $E\Rightarrow t+s = t$.\footnote{Recall, an identity $s\approx t$ is simply the quasi-identity $\varnothing \Rightarrow s = t$.}

Let $\m A$ be an i-(u)bandoid, and let $\preceq^{\Or{A}}$ be its relation associated to $\Or{\m A}$.
It is immediate then that $\preceq^{\Or{A}}$ being a (bounded) involution partial order can be expressed via quasi-identities using the notational shorthand above. In the unital case, boundedness means $0\preceq x\preceq 1$, for all $x$.

That the condition of $\preceq$ being an involutive partial order, due to its definition, can be captured by quasi-identities is not surprising. But, it is not immediately clear why certain $\preceq$-meets or joins share this property, as they are existential in nature. Due to \Cref{t: ppK prop1}, we see that those meets/joins arising from the \eqref{eq:proj}-condition coincide with certain products; e.g., for an {\ppk} $\poset{P}$, $\Fa{x}\preceq y $ implies $x\land y = x\km y$, and consequently $\Fa{x} = x\km x'$ and $\Fa{x}\vee y = y \kp \Fa{x}$. 
We can express (conditionally) existing $\preceq$-meets of terms of the form $(E\Rightarrow)$ $r = s\land t$.
Indeed, this will be read as shorthand for (quasi-) identities resulting from $(E\Rightarrow)$ $r \preceq s$ and $(E\Rightarrow)$ $r\preceq t$, along with the quasi-identities resulting from $(E~\&~)$ $x \preceq s ~\&~ x\preceq t \Rightarrow x \preceq r$, which we will denote by $(E\Rightarrow)$ $s\land t \preceq r$. We may express $(E~\Rightarrow)$ $r= s\vee t$ in a dual manner.

In this way, the set expressing $\fc{x}=x \land x'$ exists and thus $\fc{x}\preceq \tc{x}$ expresses \ref{eq:kr}.
So $\Or{\m A}$ is a pseudo-Kleene poset whenever, in addition to the set expressing it being an involutive poset, it satisfies these sets of (quasi-) identities.
Similarly, $\fc{x}\preceq y \Rightarrow xy = x\land y$ expresses the \eqref{eq:proj}-condition.

Now, if $\m A$ is an algebra satisfying the above list of (quasi)-identities, $\Or{\m A}$ is a {\ppk}, yet this is not enough to ensure that $\m A$ coincides with $\Ar{\poset{P}}$ for some {\ppk} $\poset{P}$, as it is not guaranteed that $\cdot^{\m A}$ coincides with $\cdot^{\Or{\m A}}$ (see the example below). That is, the class $(\Var{u})\Var{\ppkA}$ is properly contained in the class, in fact quasi-variety, of i-(u)bandoids $\m A$ such that $\Or{\m A}$ is a {\ppk}.
\begin{example}
   Consider the i-ubandoid $\m B$ over $\{0,\ee,1\}$ determined by $\ee'=\ee$, $0\cdot x = 0$, and $\ee\cdot x$ equals $1$ if $x= 0$ else it is $\ee$. Here, one may verify that $\Or{\m B}$ is the 3-element Kleene lattice $\m{SK}$ (and thus $\m B$ satisfies the aforementioned quasi-identities). However,  $\Ar{\m{SK}}= \m{MK}$ via \Cref{thm:4}, which is not isomorphic to $\m B$ as $\ee\cdot^{\m{MK}} 0 = \ee \neq 1=\ee \cdot^{\m B}0$, so $\m B$ is not an {\ppkA}-algebra as $\m{SK}$ is the only 3-element {\ppk} up to isomorphism. 
\end{example}

But the condition that $\Or{\m A}$ is a (bounded) {\ppk} such that $\cdot^{\m A}$ coincides with $\cdot^{\Or{\m A}}$ can, of course, be written as a set of quasi-identities; e.g., take the sets for $y + \fc{x} = \fc{x}\vee y$ and $xy = x\land (y+\fc{x})$. 
On the other hand, \Cref{t: ppK prop1} verifies that $\Ar{\poset{P}}$ satisfies this set of quasi-identities when $\poset{P}$ is a (bounded) {\ppk}, and moreover, $\leq^{\poset{P}}$ coincides with $\preceq^{\Ar{\poset{P}}}$ by \Cref{t: ppK prop}(6).
The following theorems are therefore immediate.

\begin{theorem}\label{t: qe of llpk}
    The class of (unital) {\ppkA}-algebras forms a quasi-variety of i-(u)bandoids. Moreover, an i-(u)bandoid $\m A$ is a (unital) {\ppkA}-algebra iff $\Or{\m A}$ is a  (bounded) {\ppk} and $\cdot^{\m A}$ coincides with $\cdot^{\Or{\m A}}$.
\end{theorem}

\begin{theorem}\label{t: (u)llpk equiv}
    The following hold for any (unital) {\ppkA}-algebra $\m A$ and  (bounded) {\ppk} $\poset{P}$:
    \begin{enumerate}
        \item $\Ar{\poset{P}}$ is a (unital) {\ppkA}-algebra.
        \item $\Or{\m A}$ is a (bounded) {\ppk}.
        \item $\m A = \Ar{\Or{\m A}}$ and $\poset{P} = \Or{\Ar{\poset{P}}}$.
    \end{enumerate}
\end{theorem}

In light of \Cref{t: llpk is mc}, and for the sake of brevity, we provide the following definition.
\begin{definition}
    A \emph{McCarthy pseudo-Kleene (MPK) poset} is a bounded {\ppk} satisfying the \ref{eq:pspc}.   
\end{definition}

Now, from \Cref{t: pK-Mc}, \Cref{anacardo}\eqref{item: ab as lat ops}, and \Cref{t: qe of llpk}, McCarthy algebras form a subvariety of unital \ppkA-algebras. Therefore, in conjunction with \Cref{t: llpk is mc} and \Cref{t: (u)llpk equiv}, the following is immediate.

\begin{corollary}\label{t: M MPK equiv}
    McCarthy algebras are a subvariety of unital {\ppkA}-algebras.
    Moreover, for $\m A$ a McCarthy algebra and $\poset{P}$ an MPK poset, the following hold:
    \begin{enumerate}
        \item $\Or{\m A}$ is an MPK poset.
        \item $\Ar{\poset{P}}$ is a McCarthy algebra.
        \item $\m A = \Ar{\Or{\m A}}$ and $\poset{P} = \Or{\Ar{\poset{P}}}$.
    \end{enumerate}
\end{corollary}
Interestingly, examples of MPK posets can be found in the field of quantum logic. Recall that, given a separable Hilbert space $\mathcal{H}$, an \emph{effect} on $\mathcal{H}$ is a bounded self-adjoint linear operator $A$ over $\mathcal{H}$ satisfying, for any density operator $\rho$ over $\mathcal{H}$, the condition $0\leq \mathrm{Tr}(\rho A)\leq 1$. The set of all such effects will be denoted by $\mathcal{E(H)}$, while the set of projection operators over $\mathcal{H}$ will be denoted by $P(\mathcal{H})$ (see Section \ref{sec:prel_invposetsandlattices}). Effects can be regarded as quantum experimental (fuzzy) propositions concerning magnitudes of physical observables over the system modelled by $\mathcal{H}$. It can be seen that any effect $A$ can be uniquely associated (via the Spectral Theorem) to a mapping $M^A :\mathbb{R}\to P(\mathcal{H})$, called a \emph{spectral family}, satisfying the following conditions, for any $\lambda,\eta\in\mathbb{R}$:\label{pag:examplespectral ordering}
\begin{itemize}
    \item $\lambda\leq\eta$ implies $M^A (\lambda)\leq_{c} M^A (\eta)$;
    \item $M^{A}(\lambda)=\bigwedge_{\lambda<\mu}M^{A}(\mu)$;
    \item $M^{A}(\mu)=\mathbb{O}$ ($M^{A}(\mu)=\mathbb{I}$), for any $\mu<0$ ($\mu\geq 1$), 
\end{itemize}
where $\leq_{c}$ is the canonical lattice-ordering over $P(\mathcal{H})$ (see Section \ref{sec:prel_invposetsandlattices}). Now, by virtue of the spectral family representation,  $\mathcal{E}(\mathcal{H})$ can be ordered by means of the so-called \emph{Olson spectral ordering}, upon setting, for any $A,B\in\mathcal{E}(\mathcal{H})$: $$A\leq_{s}B\quad\text{ iff }\quad M^{B}(\lambda)\leq_{c}M^{A}(\lambda),\text{ for any }\lambda\in\mathbb{R}.$$ Letting, for any $A\in\mathcal{E}(\mathcal{H})$, $A':=\mathbb{I}-A$, the structure
\[
\mathbf{E}^{s}(\mathcal{H})= \langle \mathcal{E}(\mathcal{H}),\leq_{s},{}',\mathbb{O},\mathbb{I} \rangle 
\]
turns out to be a pseudo-Kleene (complete) lattice satisfying the sp-condition \cite{Fazio}.

It can be seen that $\mathbf{E}^{s}(\mathcal{H})$ does not satisfy the psp-condition, for any separable Hilbert space $\mathcal{H}$ such that $\mathrm{dim}~\mathcal{H}>1$. Indeed, it is well known that the orthomodular lattice $\mathbf{P}(\mathcal{H})$ of projection operators over $\mathcal{H}$ is a complete subalgebra of $\mathbf{E}^{s}(\mathcal{H})$ corresponding to the set of its \emph{sharp} elements \cite{DeGR,GLP}. Furthermore, it is not difficult to see that the psp-condition holds in $\mathbf{P}(\mathcal{H})$ if and only if its elements are pairwise commuting (in the sense of orthomodular lattice theory, see \cite[Sec. II]{Beran}), to the effect that $\mathbf{P}(\mathcal{H})$ is a complete Boolean algebra \cite[Sec. II.4, Corollary 4.6]{Beran}. And this is not the case, at least whenever $\mathrm{dim}~\mathcal{H}>1$. However, for any separable Hilbert space $\mathcal H$, some (even non-distributive) substructures of $\mathbf{E^{s}}(\mathcal{H})$ are examples of MPK posets.
\begin{example}Let us consider the following projection operators over $\mathbb
{C}^{2}$: \[P=\begin{pmatrix}
1 & 0 \\
0 & 0
\end{pmatrix},\quad \mathbb{I}-P=Q=\begin{pmatrix}
0 & 0 \\
0 & 1
\end{pmatrix},\quad R=\begin{pmatrix}
\frac{1}{2} & \frac{1}{2} \\
\frac{1}{2} & \frac{1}{2}
\end{pmatrix}.\]
Let us also consider the effects $\frac{1}{3}(\mathbb{I}-P),\ \frac{1}{3}(\mathbb{I}-Q),\ \frac{1}{3}(\mathbb{I}-R)$. It can be seen that, for any $X\in\{P,Q,R,\mathbb{O}\}$, the spectral family $M^{\frac{1}{3}(\mathbb{I-X})}:\mathbb{R}\to P(\mathbb{C}^{2})$ associated to $\frac{1}{3}(\mathbb{I-X})$ is given by \[M^{\frac{1}{3}(\mathbb{I-X})}(\lambda)=\begin{cases}
    \mathbb{O}&\text{ if }\lambda<0;\\
    X&\text{ if }0\leq\lambda<\frac{1}{3}\\
    \mathbb{I}&\text{ if }\lambda\geq\frac{1}{3},
\end{cases}\]
where $\mathbb{O}$ and $\mathbb{I}$ are the null and the identity operators over $\mathbb{C}^{2}$, respectively. Note that, for any $X\in\{P,Q,R,\mathbb{O}\}$, $(\frac{1}{3}(\mathbb{I}-X))'=\frac{2}{3}\mathbb{I}+\frac{1}{3}X$. Applying the spectral theorem, its associated spectral family $M^{\frac{2}{3}\mathbb{I}+\frac{1}{3}X}:\mathbb{R}\to P(\mathbb{C}^{2})$ is defined as follows: \[M^{\frac{2}{3}\mathbb{I}+\frac{1}{3}X}(\lambda)=\begin{cases}\mathbb{O}&\text{ if }\lambda<\frac{2}{3};\\
\mathbb{I}-X&\text{ if }\frac{2}{3}\leq\lambda<1;\\
\mathbb{I}&\text{ if }1\leq\lambda.
\end{cases}\]
It can be seen that the set $A=\{\frac{1}{3}(\mathbb{I}-X),\frac{2}{3}\mathbb{I}+\frac{1}{3}X:X\in\{P,Q,R,\mathbb{O}\}\}\cup\{\mathbb{I},\mathbb{O}\}$ is the universe of a sub-algebra $\alga$ of $\mathbf{E}^{s}(\mathbb{C}^{2})$ whose Hasse diagram has the following shape: 
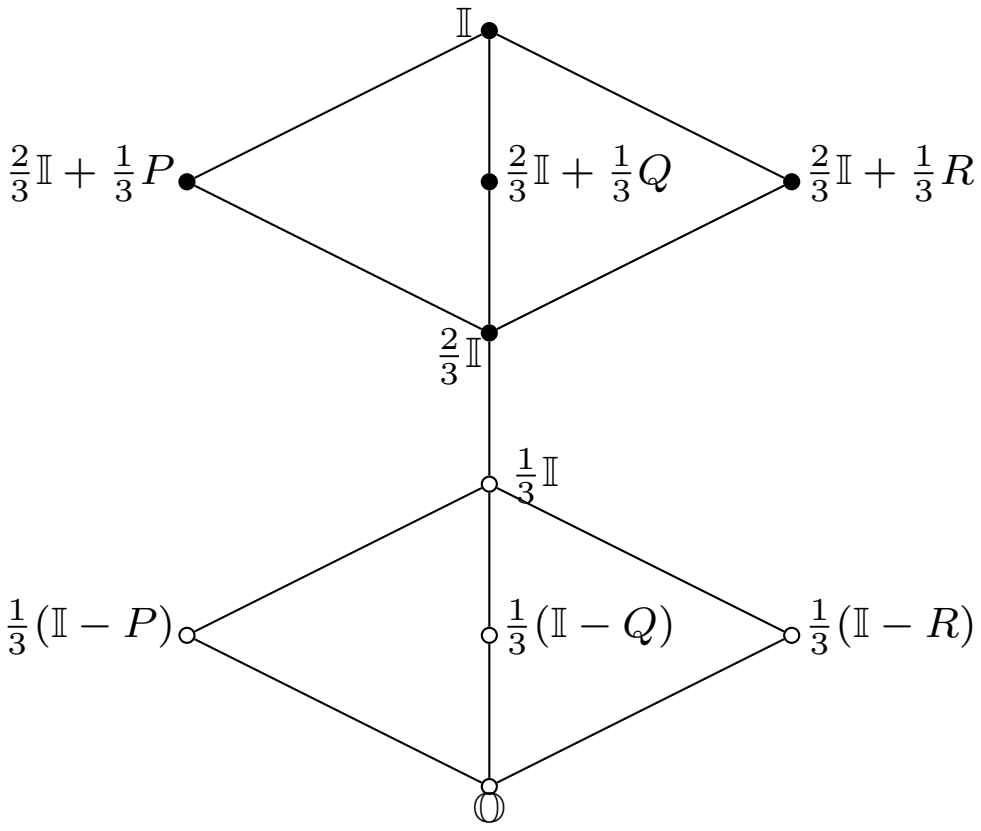
\begin{center}
\begin{tikzpicture}[>=latex,line join=bevel, font = \small, every node/.style={circle, draw, fill=white}, inner sep = 1pt, baseline={(current bounding box.center)}, node distance = 1cm]
\node[label = {[below] \scriptsize$\mathbb{O}$}] (bot) at (0,0) {};
\node[label = {[right] \scriptsize$\frac{1}{3}(\mathbb{I}-Q)$}, above of = bot] (b) {};
\node[draw = none, fill=none, left of = b] (a') {};
\node[draw = none, fill=none, right of = b] (c') {};
\node[label = {[right]\scriptsize$\frac{1}{3}\mathbb{I}$}, above of = b] (top) {};
\node[label = {[left]\scriptsize$\frac{1}{3}(\mathbb{I}-P)$},  left of = a'] (a){};
\node[label = {[right]\scriptsize$\frac{1}{3}(\mathbb{I}-R)$},  right of = c'] (c){};
\draw (bot) -- (a) -- (top) -- (c) -- (bot);
\draw (bot) -- (b) -- (top);
\node[label = {[below left] \scriptsize$\frac{2}{3}\mathbb{I}$}, above of = top, fill = black] (1bot) {};
\node[label = {[right] \scriptsize$\frac{2}{3}\mathbb{I}+\frac{1}{3}Q$}, above of = 1bot, fill = black] (1b) {};
\node[draw = none, fill=none, left of = 1b] (1a') {};
\node[draw = none, fill=none, right of = 1b] (1c') {};
\node[label = {[left]\scriptsize$\mathbb{I}$}, above of = 1b, fill = black] (1top) {};
\node[label = {[left]\scriptsize$\frac{2}{3}\mathbb{I}+\frac{1}{3}P$},  left of = 1a', fill = black] (1a){};
\node[label = {[right]\scriptsize$\frac{2}{3}\mathbb{I}+\frac{1}{3}R$},  right of = 1c', fill = black] (1c){};
\draw (top) -- (1bot) -- (1a) -- (1top) -- (1c) -- (1bot);
\draw (1bot) -- (1b) -- (1top);
\end{tikzpicture}
\end{center}
A close look shows that $\alga$ is a MPK lattice.
Indeed, it is isomorphic to the ($\preceq$-ordering of) the McCarthy algebra $M_3[\mathbf{2}]$, obtained by applying the construction in \Cref{ex: 10elm} to the 5-element modular but non-distributive lattice $M_3$.
\end{example}
\subsection{A categorical equivalence}
In order to turn Theorem \ref{t: (u)llpk equiv} and Corollary \ref{t: M MPK equiv} into the objectual parts of some categorical equivalences, we must define the appropriate categories by specifying the morphisms. On the one hand, (unital) {\ppkA}-algebras and McCarthy algebras form algebraic categories, $(\Cat{u})\Cat{\ppkA}$ and $\Cat{M}$, respectively, where the morphisms are the usual algebraic homomorphisms. 
We now develop a suitable notion of morphism for (bounded) {\ppk}s.

Let $\poset{P}$ and $\poset{Q}$ be {\ppk}s. 
A function $\phi:P\to Q$ is called a \emph{\ppkA~morphism} if $\phi$ preserves the involution, and satisfies:
\begin{equation}\label{eq: llpk morph}
\tag{llo-preservation}
    \Fa{x}\leq^\poset{P} y \implies \phi(x \land^\poset{P} y) = \phi(x) \land^\poset{Q} \phi(y).
\end{equation}
It is therefore clear from \ref{eq: llpk morph} that {\ppkA} morphisms preserve the order, the (definable) unary operation $\Fa{\_}$, and those meets arising from \eqref{eq:proj}. 
A \emph{bounded {\ppkA} morphism} is simply a {\ppkA} morphism that preserves the bounds.

Clearly, the identity map $\mathrm{id}_P$ over the underlying set $P$ of a (bounded) {\ppk} is a (bounded) {\ppkA} morphism. 
Moreover, it is easy to see that (bounded) {\ppkA} morphisms are closed under composition. Indeed, if $\poset{P}\xrightarrow{\phi}\poset{Q}\xrightarrow{\psi}\poset{R}$, clearly $\psi\circ\phi$ preserves the order, involution, and operation $\Fa{\_}$. That \ref{eq: llpk morph} holds for $\psi\circ\phi$ follows since $\Fa{x}\leq^\poset{P} y \implies \Fa{\phi(x)}\leq \phi(y)$, as $\phi$ preserves $\Fa{\_}$ and the order of $\poset{P}$, and thus
$$\psi(\phi(x \land^\poset{P} y))
=\psi(\phi(x) \land^\poset{Q} \phi(y))
= \psi(\phi(x)) \land^\poset{R}  \psi( \phi(y)),  $$
since $\phi$ and $\psi$ satisfy \ref{eq: llpk morph}.
As function composition is associative, the following is immediate from the observations above.

\begin{proposition}\label{t: llpk cat}
    The class of (bounded) {\ppk}s with (bounded) {\ppkA} morphisms forms a category $(\Cat{b})\Cat{LLPK}$, and MPK posets form a full subcategory $\Cat{MPK}$ of $\Cat{bLLPK}$.
\end{proposition}

Towards establishing our equivalence, we verify the following lemmas.

\begin{lemma}\label{t: llpk morphs} 
    Any (bounded) {\ppkA} morphism between {\ppk}s $\poset{P}$ and $\poset{Q}$ is a homomorphism between the {\ppkA} algebras $\Ar{\poset{P}}$ and $\Ar{\poset{Q}}$.
\end{lemma}
\begin{proof}
    Since the involution (and, if bounded, the constants) is preserved by a (bounded) {\ppkA} morphism $\phi: P\to Q$, it suffices to show that  $\phi$ preserves $\km$. Let $x,y\in P$. 
    Since $\Fa{x}\leq^\poset{P} \Fa{x}\vee^\poset{P} y$, from \ref{eq: llpk morph} we have $$\phi(x\km y):= \phi(x\land^\poset{P}(\Fa{x}\vee^\poset{P} y)) = \phi(x)\land^\poset{Q}\phi(\Fa{x}\vee^\poset{P} y).$$
    As $\Fa{x} \leq^\poset{P} \Ta{y}$ by \ref{eq:kr}, we have $\Fa{x} \vee^\poset{P} y \leq^\poset{P} \Ta{y}$, and thus applying the De~Morgan dual of \eqref{eq: llpk morph} yields $\phi(\Fa{x} \vee^\poset{P} y)=\phi(\Fa{x})\vee^\poset{Q} \phi(y)$. Since $\phi$ preserves $\Fa{\_}$, we obtain
    \begin{equation*}
\phi(x)\cdot^\poset{Q}\phi(y):=\phi(x)\land^\poset{Q} (\Fa{\phi(x)}\vee^\poset{Q} \phi(y)) = \phi(x\km y).
\qedhere
\end{equation*}
\end{proof}

\begin{lemma}\label{t Mc morphs}
        Any homomorphism between two (unital) {\ppkA}-algebras $\m A$ and $\m B$ is a (bounded) {\ppkA} morphism between $\Or{\m A}$ and $\Or{\m B}$.
\end{lemma}
\begin{proof}
Let $h:A \to B$ be an i-(u)bandoid homomorphism. 
By assumption, $h$ preserves the involution and, if the units are present, the bounds since they are constants.
That it preserves $\Fa{\_}$ follows since $h$ preserves the operations and $\Fa{x} = \fc{x}:= x\cdot^{\m A} x'$ holds for $\m A$ (\Cref{t: (u)llpk equiv}). 
Similarly, $h$ preserves the order since $\preceq^{\Or{\m A}}$ is defined by a conjunction of equations amongst terms, which are preserved by $h$. Finally, towards establishing that \ref{eq: llpk morph} holds for $h$, suppose $\Fa{x}\preceq^{\Or{\m A}} y$. 
On the one hand, it follows that $x\land y = x\cdot y$ (\Cref{t: ppK prop}\eqref{a:basic}), and hence $h(x\land^{\Or{\m A}} y)= h(x\mc y)= h(x)\mc h(y)$ since $h$ is a homomorphism.
On the other hand, $\Fa{x}\preceq^{\Or{\m A}} y$ implies $\Fa{h(x)}\preceq^{\Or{\m B}} h(y)$ since $h$ preserves  $\Fa{\_}$ and the order. 
By the same reasoning, 
$h(x)\mc h(y) = h(x)\land^{\Or{\m B}} h(y)$. Hence $h$ satisfies \ref{eq: llpk morph}, and is therefore a bounded {\ppkA} morphism.
\end{proof}
By the results above, and by taking $\Or{f},\Ar{f}:=f$ for a function $f$, it is clear that $\Or{\_}$ and $\Ar{\_}$ are functors witnessing the isomorphism below.
\begin{corollary}\label{t: catequiv0}
    The category of (unital) {\ppkA}s $(\Cat{u})\Cat{\ppkA}$ is isomorphic to that of (bounded) {\ppk}s.
\end{corollary}
And thus, via \Cref{t: M MPK equiv}, we arrive at the following:
\begin{corollary}\label{t: catequiv}
    The category of McCarthy algebras $\Cat{M}$ is isomorphic to that of MPK posets $\Cat{MPK}$.
\end{corollary}

\subsection{McCarthy pseudo-Kleene posets as colimits of Kleene lattices}

It is obvious that Kleene lattices form a subclass of bounded 
{\ppk}s; indeed, they are pseudo-Kleene posets that are lattice-ordered and thus satisfy the \eqref{eq:proj}-condition. Moreover, since they are also distributive lattices, the \ref{eq:pspc} holds (as it is a special instance of distributivity), and thus they form a subclass of MPK posets.
Similarly, as they preserve all meets/joins, Kleene lattice homomorphisms are clearly bounded {\ppkA}-morphisms. 
In this way, the category $\Cat{K}$ of Kleene lattices forms a subcategory of $\Cat{MPK}$; however, it does not form a full subcategory (see Example~\ref{ex:nonfull}).

Therefore, via \Cref{t: catequiv}, the class $\Cat{M}_K$ of algebras $\Ar{\m K}$, for $\m K$ a Kleene lattice (or equivalently, all McCarthy algebras $\m A$ such that $\Or{\m A}$ is a Kleene lattice), forms a subcategory (denoted again by) $\Cat{M}_K$ of McCarthy algebras, and thus also {\ppkA}-algebras.
In this way, by a \emph{Kleene subalgebra} of a {\ppkA}-algebra $\m A$, we refer to a subalgebra $\m B\leq \m A$ for which $\m B \in \Cat{M}_K$. 

\begin{example}\label{ex:nonfull}
    It is not difficult to verify that $\Cat{K}$ is not a full subcategory of $\Cat{MPK}$. 
    In \cite[Lem.~5.26]{BSt2025} (see also \cite[Lem.~2.3]{Guzmanalg}), if $\m A$ is a nontrivial McCarthy algebra for which $B_0:=\{x\in A: \fc{x} = 0\} = \{0,1\}$, then the function $f$ mapping $x\mapsto x$ if $x\in B_0$, otherwise $x\mapsto \ee$, is a homomorphism from $\m A$ to $\m{MK}$. 
    However, $f$ does not preserve any meet of the form $a\land b$, with respect to $\preceq$-order, whenever $a\land b \in B_0$ but $a,b\in A\setminus B_0$.
    For an example of such an algebra, that happens to yield a Kleene lattice in the $\preceq$-order, consider the subalgebra $\m A$ formed from $N_5[\m 2]$ (see Example~\ref{ex: 10elm}) that omits the elements $\fc{a}$ and $\tc{a}$.
    Clearly $\Or{\m A}$ is a Kleene lattice (see Example~\ref{melagrana10}), as it is distributive. 
    However, $\fc{b}\land \fc{c} = \fc{\bot}$ ($= 0$) but $\fc{b},\fc{c}\not\in B_0 = \{\fc{\bot},\tc{\bot} \}$. 
\end{example}

We now wish to establish that any subalgebra $\mathrm{Sg}(a,b)$ generated by $\preceq$-comparable elements $a\preceq b$ from a McCarthy algebra must be a member of $\Cat{M}_K$. 

\begin{lemma}\label{curcuma}
Let $\alga$ be a McCarthy algebra and $a,b\in A$. If $a\preceq b$, then $\mathrm{Sg}_{\m A}(a,b)\in\Cat{M}_K$. 
\end{lemma}
\begin{proof}
Let $\m S = \mathrm{Sg}_{\m A}(a,b)$. 
We claim that $\m S$ must be a homomorphic image of the $2$-generated free McCarthy algebra $\m{F}(x,y)$. 
Indeed, consider the congruence $\cng$ generated by the pairs $(x,xy)$ and $(y,y+x)$. 
Then the cosets $\bar x:= x/{\cng}$ and $\bar y:=y/{\cng}$ satisfy $\bar x \preceq \bar y$ in the quotient $\mathbf{F}(x,y)/{\cng}$.
Consequently, $\m S$ is a homomorphic image of $\mathbf{F}(x,y)/{\cng}$ via the map extending $\bar x\mapsto a$ and $\bar{y}\mapsto b$, from which the claim follows.
Now, by \Cref{c:free2facts}(1), $\Or{\m{S}} := \mathcal{S}$ must be a lattice.

Let $\poset{S}^\ell:=\str{S, \land,\vee,{'},0,1}$ be the expansion of $\poset{S}$ by the (total) lattice operations of $\land$ and $\vee$. 
Since $\poset{S}$ satisfies the \ref{eq:pspc}, it satisfies the sp-condition (\Cref{t:psp->sp}), thus so too does $\poset{S}^\ell$. That is, $\poset{S}^\ell$ is a super-paraorthomodular pseudo-Kleene lattice. 
Hence, by \Cref{t:subKleene}, the sub-pseudo-Kleene lattice $\poset{B}^\ell:=\mathrm{Sg}_{\poset{S}^\ell}(a,b)$ is a Kleene lattice.
Let $\poset{B}= \str{B,\leq,{'},0,1}$ be the bounded pseudo-Kleene poset reduct of $\poset{B}^\ell$. Hence $\poset{B}$ is an MPK poset, and thus $\m B := \Ar{\poset{B}}$ is a McCarthy algebra. As $\poset{B}$ is a Kleene lattice, it follows that $\m B\in \Cat{M}_K$.

Now, on the one hand, $\m B \leq \m S$ by the categorical equivalence (\Cref{t: catequiv}). 
On the other hand, since $\m B\leq \m A$ and $a,b\in B$, it follows that $\m S \leq \m B$ as $\m S = \mathrm{Sg}_{\m A}(a,b)$. 
Therefore $\m S = \m B \in \Cat{M}_K$.
\end{proof}

Our next goal is to show that, although a McCarthy algebra may have proper subalgebras that do not arise out of Kleene lattices, every McCarthy algebra always has \textquotedblleft enough\textquotedblright~ Kleene subalgebras -- more precisely, it can be viewed as the union of its (maximal) Kleene subalgebras.

\begin{lemma}\label{prezzemolo}
    Let $\m A$ be any unital {\ppkA}-algebra. Then $\m A$ is a union of subalgebras from $\Cat{M}_K$.
\end{lemma}
\begin{proof}
$\alga$ is the union of its $1$-generated subalgebras, which belong to $\Cat{M}_K$ by Lemma \ref{curcuma}.
\end{proof}


\begin{corollary}\label{nocemoscata}
    Any unital {\ppkA}-algebra $\m A$ is the join (in its own lattice of subalgebras) of its subalgebras in $\Cat{M}_K$. In particular, this holds for $\m A$ a McCarthy algebra.
\end{corollary}

\begin{proof}
    Let $\alga$ be a unital {\ppkA}-algebra. Suppose ex absurdo that $\alga > \algb = \bigvee \{ \algc \in \Cat{M}_K:\algc \leq \alga \}$. 
    Then there exists some $a \in A$ such that $a \notin B$. Since $\mathrm{Sg}(a) \in \{ \algc \in \Cat{M}_K: \algc \leq \alga \}$ by \Cref{prezzemolo}, we have that $a \in \mathrm{Sg}(a) \subseteq B$, a contradiction.
\end{proof}
\begin{definition}Let $\mathcal{P},\mathcal{Q}$ be pseudo-Kleene posets. A \emph{pseudo-Kleene orthohomomorphism} is a mapping $f:P\to Q$ which is order-preserving and, moreover, preserves $'$ and local bounds, i.e. $f(\Fa{x})=\Fa{f(x)}$, for any $x\in P$.
\end{definition}
We observe that MPK posets, together with pseudo-Kleene orthohomomorphisms, form a super-category $\Cat{MPK}^{*}$ of $\Cat{MPK}$. We denote by $\Cat{K}^{*}$ the full sub-category of $\Cat{MPK}^{*}$ whose objects are Kleene lattices. 

Before proceeding, let us recall some definitions from basic category theory. Let $\Cat{J}$ be a (small) category and let $\Cat{C}$ be a category. 
Recall that a (small) \emph{$\Cat{J}$-shaped diagram} in $\Cat{C}$ is a covariant functor $F: \Cat{J} \to \Cat{C}$. 
A special case arises when $\Cat{J} := \mathbf{J}$ is a poset (not necessarily directed) and $\Cat{C}$ is the algebraic category of $\tau$-algebras, for $\tau$ a similarity type. 
In this case, if $i,j \in J$ are such that $i \leq^\mathbf{J} j$, we denote $F(i)$ by $\alga_i$ and we call it a \emph{fibre} of the diagram; likewise, we denote $F(i,j): \alga_i \to \alga_j$ by $p_{ij}$ and we call it a \emph{transition map}.

For the sake of brevity, when $F: \Cat{J} \to \Cat{C}$ is a $\Cat{J}$-shaped diagram in an algebraic category $\Cat{C}$, we say that $F$ is a diagram of algebras in $\Cat{C}$.

Let $F$ be a $\Cat{J}$-shaped diagram in $\Cat{C}$. 
Let $C \in Ob(\Cat{C})$ and let, for any $j \in Ob(\Cat{J})$, $\phi_j$ be a morphism from $F(j)$ to $C$. 
The pair $\langle C, \{ \phi_j \}_{j \in Ob(\Cat{J})} \rangle$ is said to be a \emph{co-cone} of $F$ if $\phi_j \circ F(f) = \phi_i$, for every morphism $f: i \to j$.

Finally, if $F$ is a $\Cat{J}$-shaped diagram in $\Cat{C}$, a co-cone $\langle C, \{ \phi_j \}_{j \in Ob(\Cat{J})} \rangle$ of $F$ is said to be a \emph{colimit} of $F$ if for any co-cone $\langle D, \{ \psi_j \}_{j \in Ob(\Cat{J})} \rangle$ of $F$ there is a unique morphism $u: C \to D$ such that the following diagram commutes for every $i \in Ob(\Cat{J})$:
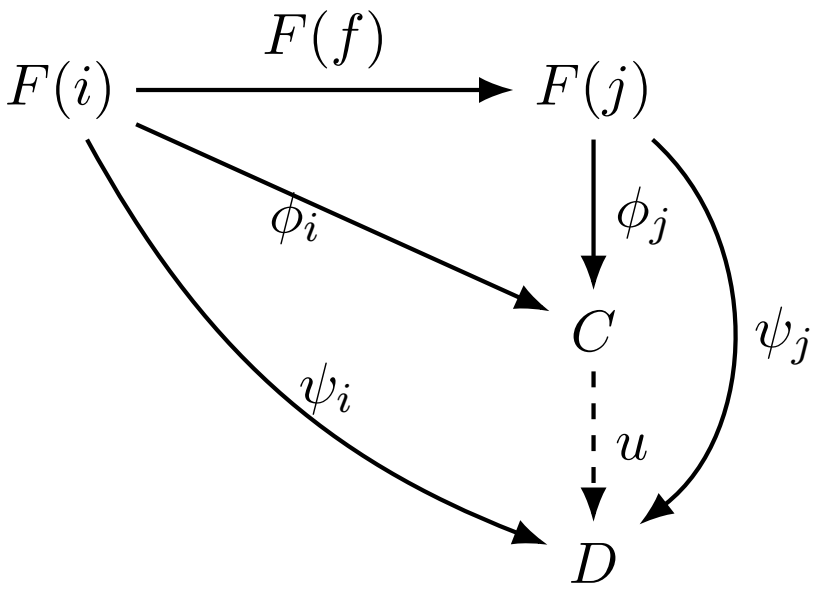
\[
\begin{tikzpicture}[
  node distance=2cm and 2.5cm, 
  every node/.style={font=\normalsize},
  obj/.style={},
  arrow/.style={-{Latex}, thick}
]

\node[obj] (A1) at (0,0) {$F(i)$};
\node[obj] (A2) [right=of A1] {$F(j)$};
\node[obj] (L) [below=1cm of A2] {$C$};
\node[obj] (N) [below=1cm of L] {$D$};

\draw[arrow] (A1) -- node[above] {$F(f)$} (A2);
\draw[arrow] (A1) to node[left] {$\phi_i$} (L);
\draw[arrow] (A2) -- node[right] {$\phi_j$} (L);
\draw[dashed, arrow] (L) to node[right] {$u$} (N);
\draw[arrow] (A1) to[bend right=20] node[right] {$\psi_i$} (N);
\draw[arrow] (A2) to[bend left=50] node[right] {$\psi_j$} (N);


\end{tikzpicture}
\]

\begin{theorem}\label{ficodaddolo}
   Every object of $\Cat{MPK}^{*}$ 
   is the reduct of a colimit of a diagram in $\Cat{K}^{*}$.
\end{theorem}

\begin{proof}
    Let $\alga$ be an  MPK poset. 
    Let $\mathbf{J}$ be the poset of all subalgebras of $\mathfrak{A}(\alga)$ that are objects in $\Cat{M_K}$. 
    Then we can form a $\mathbf{J}$-shaped diagram $F$ in $\Cat{K}^{*}$ such that, for every $j \in J$, $\alga_j = \mathfrak{P}(j)$ and whose transition maps $p_{ij}$ are the inclusion morphisms (which are $\Cat{K}^{*}$-morphisms). 
    Moreover, for any $j \in J$, let $\phi_j$ be the inclusion map from $\alga_j$ to $\alga$. 
    Clearly, the pair $(\alga, \{ \phi_j \}_{j \in J})$ is a co-cone of $F$, since $\phi_j \circ p_{ij} = \phi_i$, for every transition map $p_{ij}$.

    We want to show that $(\alga, \{ \phi_j \}_{j \in J})$ is a colimit of $F$. 
    Let then $(\algb, \{ \psi_j \}_{j \in J})$ be a co-cone of $F$. 
    We define a map $u: A \to B$ as follows. 
    If $a \in A$, by \Cref{prezzemolo} we have that for some $j \in J$, $\phi_j^{-1}(a)$ exists in $\alga_j$. 
    As a consequence, we let $u(a) = \psi_j(\phi_j^{-1}(a))$. Observe that, although such a $j$ need not be unique, the proof of \Cref{prezzemolo} implies that $\alga_j$ can always be so chosen that $\mathfrak{A}(\alga_j) = j$ is the subalgebra generated by $a$ in $\mathfrak{A}(\alga)$.
    For any $i \in J$ and for any $a \in A_i$, we have that $u(\phi_i(a)) := \psi_i(\phi_i^{-1}(\phi_i(a)) = \psi_i(a)$. By Lemma~\ref{curcuma}, if $a \preceq b$, then $\mathrm{Sg}_{\m A}(a,b)\in\Cat{M}_K$. So there exists an object $j$ in the diagram that simultaneously contains $a$ and $b$, such that $\psi_j$ is a morphism in $\Cat{K}^\ast$. Thus $u$ preserves the order and it is clear that the other conditions for being a pseudo-Kleene orthohomomorphism are met.

    It remains to be shown that $u$ is unique. We use once more \Cref{prezzemolo}. 
    If $v:A \to B$ is such that for any $j \in J$ and for any $a \in A_j$, $v(\phi_j (a))=\psi_j (a) = u(\phi_j (a))$, then $u=v$, since every $b \in A$ is the image of some inclusion map $\phi_j$.
\end{proof}

Observe that the preceding theorem does not guarantee that the algebraic category $\Cat{K}$ embeds in the same way into the algebraic category $\Cat{M}$. Indeed, the morphisms in the latter category are required to preserve products, and there is no guarantee that the map $u$, as defined above, does so. 
This is because, via \Cref{c:free2facts}(2), the order $\preceq$ for the free $2$-generated McCarthy algebra $\m{F}(x,y)$, which happens to be a lattice, is not distributive, and thus is not a member of $\Cat{M}_K$.
\vspace{3mm}

\emph{Competing interests.} The authors declare none.

\vspace{3mm}

\emph{Use of AI.} Chat GPT-5.5 and Microsoft Copilot (GPT-5 based) have been used for checking language and spelling, for generating the diagram before Theorem \ref{ficodaddolo}, and for an additional check on the correctness of some results (which have been independently verified by the authors). We hereby ensure that all AI-generated content is accurate and verified, that disciplinary conventions are correctly applied, and that all intellectual contribution remains entirely our own.

\vspace{3mm}

\emph{Acknowledgements.} This paper is part of an ongoing investigation on the algebras of $3$-valued logics and their role in computer science. Besides the present authors, Stefano Bonzio, Roberto Giuntini, Michele Pra Baldi, Gandolfo Vergottini and Nicolò Zamperlin are contributing to this project -- we thank all of them for fruitful discussions on the topic. We also thank two anonymous reviewers for their crucial suggestions and corrections, which helped us improve the content and readability of the paper. 
We gratefully acknowledge the support of the following funding sources:
\begin{itemize}
    \item the European Union (Horizon Europe Research and Innovation Programme), through the MSCA-RISE actions PLEXUS (Grant Agreement no 101086295) and MOSAIC (Grant Agreement no 101007627);
    \item the Italian Ministry of Education, University and Research, through the PRIN 2022 project DeKLA (``Developing Kleene Logics and their Applications'', project code: 2022SM4XC8) and the PRIN Pnrr project ``Quantum Models for Logic, Computation and Natural Processes (Qm4Np)'' (project code: P2022A52CR);
    \item Fondazione di Sardegna, through the projects ``An algebraic approach to hyperintensionality'', project code: F23C25000360007 and ``LOMEA'', project code: F83C26000350007.
    \item The European Union - NextGenerationEU, Mission 4, Component 1, under the Italian Ministry of University and Research (MUR) National Innovation Ecosystem grant ECS00000041 - VITALITY -  CUP: C43C22000380007.

\end{itemize}


\end{document}